\documentclass[a4paper]{amsart}
\usepackage[utf8]{inputenc}
\usepackage[all]{nowidow}
\usepackage{amsmath, amssymb, amsthm}
\usepackage{mathtools}
\usepackage{lmodern}
\usepackage{xcolor}
\usepackage{enumerate}
\usepackage{float}
\usepackage{xspace}

\usepackage{longtable}
\usepackage{url}
\usepackage{rotating}
\usepackage{multirow}
\usepackage{multicol}
\usepackage{booktabs}

\usepackage[margin=0.9in]{geometry}

\usepackage[pagewise, left, mathlines]{lineno}

\newcommand{\grp}[1]{\ensuremath{\mathrm{#1}}\xspace}
\newcommand{\aut}[1]{\ensuremath{\mathrm{Aut}(#1)}\xspace}

\newcommand{\symg}[1]{\ensuremath{\mathrm{Sym}(#1)}\xspace}
\newcommand{\autp}[1]{\ensuremath{\mathrm{Aut^+}(#1)}\xspace}

\newcommand{\sur}[1]{\ensuremath{\mathcal{#1}}\xspace}
\newcommand{\Epi}[1]{\ensuremath{\operatorname{Epi_o}(#1)}\xspace}
\newcommand{\cyc}[1]{\ensuremath{\mathrm{cyc}(#1)}\xspace}
\DeclareMathOperator{\lcm}{lcm}

\newcommand{\red}[1]{\bgroup\color{red}#1\egroup}
\newcommand{\blue}[1]{\bgroup\color{blue}#1\egroup}

\theoremstyle{plain}
\newtheorem{theorem}{Theorem}[section]
\newtheorem{lemma}[theorem]{Lemma}
\newtheorem{proposition}[theorem]{Proposition}
\newtheorem{corollary}[theorem]{Corollary}
\newtheorem{problem}{Problem}
\theoremstyle{definition}
\newtheorem{definition}[theorem]{Definition}

\newtheorem{remark}[theorem]{Remark}

\numberwithin{equation}{section}

\title[Enumeration of Equivalence Classes of Cyclic Groups\ldots]{Enumeration of Equivalence Classes of Cyclic Groups of Automorphisms of Riemann Surfaces}

\author{Raju Kumar Gupta}
\author{J\'an Karab\'a\v{s}}
\author{Roman Nedela}

\address[R.~Nedela]{School of Mathematical Sciences, Hebei Key Laboratory of Computational Mathematics and Applications, Hebei Normal University, Shijiazhuang, PR China}

\address[J.~Karab\'a\v{s}]{Faculty of Electrical Engineering and Information Technology,
	Slovak University of Technology, Bratislava, Slovakia}

\address[R.~K.~Gupta, J.~Karab\'a\v{s}, R. Nedela]{Mathematical Institute of the Slovak Academy of Sciences,
	Bratislava, Slovakia}

\email[R.~K.~Gupta]{raju.gupta@mat.savba.sk}
\email[J.~Karab\'a\v{s}]{jan.karabas@stuba.sk}
\email[R.~Nedela]{nedela@savbb.sk}

\begin{document}

\begin{abstract}
We investigate the enumeration of topological equivalence classes of cyclic groups of automorphisms of compact Riemann surfaces.
For a given genus and order of the group, we derive a formula for the number of these classes expressed in terms of classical number-theoretic functions.
We investigate its arithmetic properties and establish a multiplicative decomposition of its inner sum. For cyclic groups of prime order, we obtain an explicit formula involving circular binomial coefficients, which we extend to uniform signatures with periods a prime power.
\end{abstract}


\maketitle

\section{Introduction}
\noindent{}The historical origins of the subject lie in the study
of symmetries of geometric figures. Long before the formal notion
of a group was introduced, rotations of the sphere and periodic
symmetries of regular figures were already familiar. Cyclic groups
are among the simplest finite symmetry groups, and their actions
on surfaces provide elementary examples of periodic transformations.
During the eighteenth and early nineteenth centuries, surfaces
were studied mainly as geometric objects, with the torus and sphere
as familiar examples. A decisive development occurred in the
nineteenth century with the introduction of Riemann surfaces
by Bernhard Riemann. This provided a framework in which compact
orientable surfaces could be studied as complex analytic objects,
and finite cyclic actions arose naturally as groups of conformal
automorphisms. The theory of branched coverings became central.
The quotient of an orientable surface by a finite group of
orientation-preserving automorphisms is naturally endowed with
an orbifold structure, with cone points corresponding to orbits
of points with nontrivial stabilisers. The relationship between
the genus of the surface, the genus of the quotient, and the
branching data is given by the Riemann--Hurwitz formula
(see \cite{js87}).
A major advance in the topological theory of surface symmetries
was made by Jakob Nielsen in the first half of the twentieth
century. His work led to the understanding of cyclic actions
in terms of rotation numbers and orbifold data
\cite{Nielsen1937}.
By the beginning of the twentieth century, the classification
of spherical and wallpaper groups had been established
(see \cite{ConwayBurgielGoodmanStrauss2008}).
In modern mathematics, the symmetries of surfaces of higher
genera are studied within the framework of the theory of Riemann
surfaces and algebraic curves.
The theory of cyclic actions is closely related to the mapping
class group of a surface. A major milestone in this direction
was Kerckhoff's solution of the Nielsen realization problem
in 1983 \cite{Kerckhoff1983}. The theorem states that every
finite subgroup of the mapping class group of a closed orientable
surface of genus at least $2$ can be realised as a group of
isometries for some hyperbolic metric. This result gave a geometric
interpretation of finite group actions and connected their theory
with hyperbolic geometry and Teichm\"uller theory.

An orientation-preserving action of a finite group on a closed orientable surface determines a signature $\sigma=(\gamma;m_1,\ldots,m_r)$, encoding the genus of the quotient surface and the branching data. For each fixed genus $g\geq2$, the Hurwitz bound implies that the classification of finite group actions up to topological equivalence is a finite problem. Such actions have been classified up to topological equivalence for genera $g=2$ and $3$ by Broughton~\cite{broughton1991classifying}, and for genus $4$ by Bogopolsky~\cite{bogopolski1997classification} and Kimura~\cite{Kimurag4}. Kuribayashi and Kimura~\cite{Kuribayashi} derived a list of group actions for genus $5$, without distinguishing the actions up to topological equivalence. More recently, finite group actions, including cyclic ones, have been classified up to genus $9$ in~\cite{KNS}.

Among finite group actions, cyclic actions are of particular interest, both in their own right and because of their role in the enumeration of maps on surfaces~\cite{mednykh2006enumeration,mednykh2007enumeration} and cyclic coverings~\cite{kwak2008enumeration}.

\begin{problem}\label{prob1}
	Given a Fuchsian group $\Gamma$ with signature
	$\sigma=(\gamma;m_1,\ldots,m_r)$ and an integer $n>1$,
	determine the number of topological equivalence classes
	of faithful orientation-preserving actions of the cyclic
	group $\mathbb Z_n$ on closed orientable surfaces
	whose quotient orbifold has signature $\sigma$.
\end{problem}

William~J.~Harvey made fundamental contributions towards the solution of Problem~\ref{prob1} in \cite{harvey1966cyclic,Harvey1971}. In \cite{harvey1966cyclic}, he derived necessary and sufficient conditions for the existence of cyclic actions with prescribed signatures. In \cite{Harvey1971}, the author established a reduction of the enumeration problem and treated the cases where the cyclic group has prime order or $\Gamma$ is a surface group. Broughton and Wootton~\cite{BroughtonWootton2007} addressed a more general problem, allowing the target group to be finite abelian, and developed an algorithm for computing the number of equivalence classes. In the present paper, we derive an explicit enumeration formula for arbitrary finite cyclic groups.

By the Riemann existence theorem, a faithful orientation-preserving action of a finite group $\grp{G}$ on a closed orientable surface with a prescribed hyperbolic signature $\sigma$ can be described by an order-preserving epimorphism $\eta\colon\Gamma\to\grp{G}$, where $\Gamma$ is a Fuchsian group with signature $\sigma$. According to Lloyd~\cite{Lloyd}, two such actions are topologically equivalent if and only if their associated epimorphisms $\eta_1$ and $\eta_2$ satisfy $\eta_2=a\eta_1\alpha$ for some $a\in\aut{\grp{G}}$ and $\alpha\in\autp{\Gamma}$.

In the cyclic case, let $\Epi{\Gamma,\mathbb Z_n}$ denote the set of order-preserving epimorphisms from $\Gamma$ onto $\mathbb Z_n$. An explicit formula for $|\Epi{\Gamma,\mathbb Z_n}|$ was derived by Mednykh and Nedela~\cite{mednykh2006enumeration}. By Lloyd's theorem, however, the enumeration of topological equivalence classes of cyclic actions requires determining the number of orbits of the action of $\mathbb Z_n^*\times\autp{\Gamma}$ on $\Epi{\Gamma,\mathbb Z_n}$. The determination of this number is the main purpose of the present paper.
  
The paper is organised as follows. In Section~\ref{sec:preliminaries}, we recall the necessary results on Fuchsian groups, topological equivalence of group actions, and selected number-theoretic functions. In Section~\ref{sec:redplanar}, extending a result of Harvey~\cite[Theorem~14]{Harvey1971}, we reduce the enumeration problem to an algebraic problem associated with a planar signature. Section~\ref{sec:main} contains the two main results of the paper, Theorems~\ref{thm:mainformula} and~\ref{thm:cyclic-actions-enumeration}. Section~\ref{sec:arithmetic} is devoted to arithmetic properties of the enumeration formula.
We establish a multiplicative decomposition of its inner sum and
study the resulting prime power factors. We then derive an explicit
formula for cyclic actions of prime order and relate it to circular
binomial coefficients, which enumerate binary necklaces with prescribed
numbers of beads of each colour. Finally, we extend the formula to
uniform signatures with period a prime power.

\section{Preliminaries}\label{sec:preliminaries}

\subsection{Group actions on surfaces and topological equivalence}

Our main focus is on faithful, orientation-preserving actions of finite \emph{cyclic groups} on closed orientable surfaces of genus \(g\geq 2\). The cases of genus zero and one deserve separate consideration and fall outside the scope of the present paper.

Since every closed orientable surface of genus \(g\geq 2\) admits a hyperbolic structure, we recall that the group of orientation-preserving isometries of the hyperbolic plane can be identified with the group of Möbius (linear fractional) transformations preserving the upper half-plane
\[
\sur{U}=\{z\in\mathbb C\mid\operatorname{Im}(z)>0\}.
\]
These transformations have the form
\[
z\longmapsto w(z)=\frac{az+b}{cz+d},
\qquad a,b,c,d\in\mathbb R,\quad ad-bc=1.
\]
This group is denoted by \(\grp{LF}(2,\mathbb R)\). The natural action of \(\grp{SL}(2,\mathbb R)\) on \(\sur{U}\) has kernel \(\{\pm I\}\), and hence
\[
\grp{LF}(2,\mathbb R)\cong \grp{PSL}(2,\mathbb R)
=\grp{SL}(2,\mathbb R)/\{\pm I\}.
\]

We equip this group with the quotient topology induced by the usual topology on \(\grp{SL}(2,\mathbb R)\). A subgroup \(\Gamma\le \grp{PSL}(2,\mathbb R)\) is called a \emph{Fuchsian group} if it is discrete in this topology. Equivalently, its action on \(\sur{U}\) is properly discontinuous; in particular, every compact subset of \(\sur{U}\) meets only finitely many of its translates under \(\Gamma\) \cite[Chap.~5]{js87}. Since we are concerned only with cocompact Fuchsian groups, that is, those for which the quotient \(\sur{U}/\Gamma\) is compact, the term \emph{Fuchsian group} will henceforth refer exclusively to such groups. A torsion-free Fuchsian group is called a \emph{surface group}. Such a group \(\grp{K}\) acts freely on \(\sur{U}\), and the quotient \(\sur{U}/\grp{K}\) is a compact Riemann surface with fundamental group isomorphic to \(\grp{K}\). Every Fuchsian group \(\Gamma\) contains a normal torsion-free subgroup \(\grp{K}\) of finite index~\cite{nielsen1927}. Consequently, the finite quotient group \(\grp{G} \cong \Gamma/\grp{K}\) acts faithfully by orientation-preserving automorphisms on the compact Riemann surface \(\sur{S} \cong \sur{U}/\grp{K}\).

Let \(\sur{S}\) be a compact orientable surface of genus \(g\geq 2\), and let \(\mathrm{Hom}^+(\sur{S})\) denote its group of orientation-preserving homeomorphisms. A faithful action of a finite group \(\grp{G}\) on \(\sur{S}\) is specified by a monomorphism
\[
\varepsilon\colon \grp{G}\to \mathrm{Hom}^+(\sur{S}).
\]
Such an action can be realised by conformal automorphisms with respect to a suitable complex structure on \(\sur{S}\)~\cite{broughton2022equivalence}. Consequently, it can be represented by a pair of Fuchsian groups
\[
\grp{K}\lhd\Gamma<\grp{PSL}(2,\mathbb R),
\]
where \(\grp{K}\) is a surface group, together with an epimorphism
\[
\eta\colon\Gamma\to\grp{G},
\qquad \ker(\eta)=\grp{K}.
\]
Since \(\grp{K}\) is torsion-free, \(\eta\) preserves the orders of all elements of finite order in \(\Gamma\). Such an epimorphism is called \emph{order-preserving}, or equivalently a \emph{surface kernel epimorphism}~\cite{Lloyd}. The epimorphism \(\eta\) is obtained from \(\varepsilon\) and a homeomorphism identifying \(\sur{U}/\grp{K}\) with \(\sur{S}\). In particular, the original action \((\grp{G},\sur{S})\) is topologically equivalent to
\[
\bigl(\Gamma/\ker(\eta),\sur{U}/\ker(\eta)\bigr),
\]
where \(\Gamma/\ker(\eta)\cong\grp{G}\) acts by conformal automorphisms on the compact Riemann surface \(\sur{U}/\ker(\eta)\).

The quotient \(\sur{S}/\varepsilon(\grp{G})\) is naturally the underlying surface of the orbifold \(\sur{U}/\Gamma\). Let $\gamma$ denote its genus, and let $m_1,\ldots,m_r$
be the branch indices associated with the branch points
of the regular branched covering
\[
\sur{S}\longrightarrow\sur{S}/\varepsilon(\grp{G}).
\]
We assume \(2\leq m_1\leq\cdots\leq m_r\). The associated Fuchsian group \(\Gamma=\Gamma(\gamma;m_1,\ldots,m_r)\) has the presentation
\begin{equation}\label{eq:fuchs}
	\langle a_1,b_1,\ldots,a_\gamma,b_\gamma, x_1,x_2,\ldots,x_r\ |\ 
	x_1^{m_1}=\cdots=x_r^{m_r}=1,
	\prod_{i=1}^{\gamma}[a_i,b_i]\prod_{j=1}^{r}x_j=1\rangle.
\end{equation}
Here and throughout the paper, we use the commutator
convention $[a,b]=aba^{-1}b^{-1}$.
Each $m_i$ divides $|\grp{G}|$, and these parameters
satisfy the Riemann--Hurwitz equation
\begin{equation}\label{eq:rh}
	2-2g=|\grp{G}|\left(2-2\gamma-
	\sum_{i=1}^{r}\left(1-\frac{1}{m_i}\right)\right),
\end{equation}
where \(m_i\geq 2\) and \(m_i\mid|\grp{G}|\) for \(i=1,\ldots,r\).

For \(g\geq 2\), the Riemann--Hurwitz equation, together with the restrictions on hyperbolic signatures, yields the classical Hurwitz bound
\[
|\grp{G}|\leq 84(g-1).
\]
Consequently, only finitely many isomorphism classes of finite groups can act on a surface of fixed genus \(g\geq 2\). The tuple
\[
(\gamma;m_1,\ldots,m_r)
\]
associated with an action is called its \emph{signature}. A signature $(0;m_1,\ldots,m_r)$ is called
\emph{planar}~\cite{zieschang2006surfaces}.

More generally, we call any tuple \(\sigma=(\gamma;m_1,\ldots,m_r)\), where \(\gamma\geq 0\) and \(m_i\geq 2\), a \emph{formal signature}. We denote by \(\Theta(\sigma)\) the abstract group defined by the presentation~\eqref{eq:fuchs}, without imposing any geometric restrictions on \(\sigma\). In particular, \(\Theta(\sigma)\) need not admit a realization as a Fuchsian group with signature \(\sigma\).

We now consider the inverse problem. Given a genus \(g\geq 2\), a positive integer \(n\), and a signature \((\gamma;m_1,\ldots,m_r)\) satisfying the Riemann--Hurwitz equation with \(|\grp{G}|=n\), does there exist a group \(\grp{G}\) of order \(n\) acting on a surface \(\sur{S}\) of genus \(g\) with the prescribed signature? The Riemann--Hurwitz equation alone does not guarantee the existence of such an action. The necessary and sufficient condition is given by the following theorem.

\begin{theorem}[\cite{broughton1991classifying,harvey1966cyclic}]
	\label{thm:existence}
	A finite group \(\grp{G}\) acts on an orientable surface \(\sur{S}\) with signature \((\gamma;m_1,\ldots,m_r)\) if and only if there exists an order-preserving epimorphism
	\(
	\Gamma(\gamma;m_1,\ldots,m_r)\longrightarrow\grp{G}.
	\)
\end{theorem}

Recall that an epimorphism \(\eta\colon\Gamma\to\grp{G}\) is order-preserving if and only if
\[
|\eta(x_i)|=m_i=|x_i|,
\qquad i=1,\ldots,r.
\]
Indeed, every element of finite order in \(\Gamma\) is conjugate to a power of one of the elliptic generators \(x_i\). For an abstract group $\Theta(\sigma)$ associated with
a formal signature $\sigma=(\gamma;m_1,\ldots,m_r)$,
we use the term order-preserving epimorphism
for an epimorphism $\eta$ satisfying
$|\eta(x_i)|=m_i$ for all $i=1,\ldots,r$.

For finite cyclic groups, the existence of such an epimorphism is characterised by Harvey's arithmetic conditions on the signature.

\begin{theorem}[Harvey~\cite{harvey1966cyclic}]
	\label{thm:harvey}
	Let \(\Gamma=\Gamma(\gamma;m_1,\ldots,m_r)\) be a
	Fuchsian group, let \(n\) be a positive integer, and put
	\[
	M=\operatorname{lcm}(m_1,\ldots,m_r),
	\]
	with \(M=1\) if \(r=0\).
	There exists an order-preserving epimorphism
	\[
	\eta\colon\Gamma\longrightarrow\mathbb Z_n
	\]
	if and only if the following conditions hold:
	\begin{enumerate}
		\item
		\(\operatorname{lcm}(m_1,\ldots,m_{i-1},m_{i+1},
		\ldots,m_r) = M\) for every \(i=1,\ldots,r\);
		
		\item
		\(M\mid n\), and \(M=n\) if \(\gamma=0\);
		
		\item
		\(r\neq 1\), and \(r\geq 3\) if \(\gamma=0\);
		
		\item
		If \(M\) is even, the number of indices \(i\)
		for which \(M/m_i\) is odd is even.
	\end{enumerate}
\end{theorem}

The first condition is known as the \emph{elimination
	property}. A signature satisfying the conditions of
Theorem~\ref{thm:harvey} for a given \(n\) will be
called \emph{admissible} for the cyclic group
\(\mathbb Z_n\). The order of a cyclic group acting
faithfully on a surface of genus \(g\geq 2\) is
bounded by the following classical result.

\begin{theorem}[Wiman~\cite{harvey1966cyclic, wiman1895ueber}]
	Let \(\mathbb Z_n\) act faithfully by orientation-preserving
	homeomorphisms on a compact orientable surface of genus
	\(g\geq 2\). Then
	\[
	n\leq 4g+2.
	\]
	Moreover, this bound is sharp for every \(g\geq 2\).
\end{theorem}

We denote by \(\Epi{\Gamma,\grp{G}}\) the set of all
order-preserving epimorphisms from \(\Gamma\) onto
\(\grp{G}\). Each epimorphism \(\eta\in\Epi{\Gamma,\grp{G}}\) is determined by the images of the \(2\gamma+r\) generators of \(\Gamma\) in presentation~\eqref{eq:fuchs}. These images generate \(\grp{G}\) and satisfy the defining relations of \(\Gamma\). Topological equivalence of the corresponding actions induces an equivalence relation on \(\Epi{\Gamma,\grp{G}}\).

\begin{definition}\label{def:topeq} Let $\grp{G}$ and $\grp{G'}$ be discrete groups acting on orientable surfaces $\sur{S}$, $\sur{S}'$ with a prescribed
orientation. 
The two actions $(\grp{G}, \sur{S})$, $(\grp{G}', \sur{S}')$ are \emph{topologically equivalent}, if there is an isomorphism $a\colon \grp{G} \to \grp{G}'$ and an orientation-preserving homeomorphism $b\colon \sur{S}\to \sur{S}'$  such that $b(gx)=a(g)b(x)$, for every $x \in \sur{S}$ and for every $g \in \grp{G}$. This equivalence will be denoted by $(\grp{G},\sur{S}) \sim (\grp{G}',\sur{S}')$. 
Equivalently, if $\sur{S}=\sur{S}'$ we say
that two actions, given by embeddings $\varepsilon, \varepsilon'\colon \grp{G}\to \mathrm{Hom}^+(\sur{S})$, are topologically equivalent if there exists $a\in  \aut{\grp{G}}$ and $h\in \mathrm{Hom}^+(\sur{S})$ such that 
$\varepsilon'(a(g))=h\varepsilon(g)h^{-1}$.
\end{definition}

The following theorem, see \cite[Theorem 4]{Lloyd}, gives an algebraic criterion for the topological equivalence of group actions in terms of the associated order-preserving epimorphisms.

\begin{theorem}[{\cite[Theorem~4]{Lloyd}}]
	\label{Lloyd}
	Let \(\Gamma\) be a Fuchsian group and let
	\(\grp{G}\) be a finite group. Given
	\(\eta_1,\eta_2\in\Epi{\Gamma,\grp{G}}\),
	let \((\grp{G},\sur{S})\) and
	\((\grp{G},\sur{S}')\) be the corresponding actions.
	Then these actions are topologically equivalent if and
	only if there exist
	\(\alpha\in\autp{\Gamma}\) and
	\(a\in\aut{\grp{G}}\) such that
	\(
	\eta_2=a\eta_1\alpha.
	\)
\end{theorem}

Two order-preserving epimorphisms satisfying the
conditions of Theorem~\ref{Lloyd} are called
\emph{equivalent}, denoted by \(\eta_1\sim\eta_2\).
A recent survey of various notions of equivalence
of group actions can be found in~\cite{broughton2022equivalence}.

\subsection{Automorphisms of Fuchsian groups}

The automorphism group of the Fuchsian group $\Gamma$ with
presentation (\ref{eq:fuchs}) admits a finite presentation
\cite{mccool1996gen}. In what follows, we employ certain
automorphisms from the subgroup $\autp{\Gamma}$ of
orientation-preserving automorphisms.
We adopt the convention that generators omitted from the
description of an automorphism are fixed pointwise.

Since our main interest is the action of $\autp{\Gamma}$
on $\Epi{\Gamma,\mathbb Z_n}$, we associate with each
automorphism $\varphi\in\autp{\Gamma}$ the induced
transformation $\varphi^*$ of $\Epi{\Gamma,\mathbb Z_n}$,
defined by $\varphi^*(\eta)=\eta\circ\varphi$.
For convenience, we use multiplicative notation for the
Fuchsian group $\Gamma$ and additive notation for the
cyclic group $\mathbb Z_n$.
We represent each epimorphism $\eta\in\Epi{\Gamma,\mathbb Z_n}$
by the ordered tuple
\[
\eta=(\bar a_1,\bar b_1,\ldots,\bar a_\gamma,\bar b_\gamma;
\bar x_1,\ldots,\bar x_r),
\]
where $\bar a_i=\eta(a_i)$, $\bar b_i=\eta(b_i)$,
and $\bar x_j=\eta(x_j)$, for $i\in\{1,\ldots,\gamma\}$ and $j\in\{1,\ldots,r\}$
Since $\mathbb Z_n$ is abelian, the commutators in the
long relation of the presentation (\ref{eq:fuchs})
are mapped to zero, while the order-preserving property
ensures that each $\bar x_j$ has true order $m_j$.
Consequently, for every $\varphi\in\autp{\Gamma}$,
\begin{equation}\label{sum:condition}
	\sum_{i=1}^{r}(\varphi^*\circ \eta)(x_i)=0\pmod n.
\end{equation}
In what follows, we describe the induced transformations
$\varphi^*$ in terms of their action on the coordinates
of these tuples.

We first consider automorphisms acting on the first pair
of hyperbolic generators in the presentation
(\ref{eq:fuchs}). If $\gamma>0$, we set

\begin{equation*}
\begin{aligned}
\alpha_1\colon& a_1\mapsto a_1b_1,\ b_1\mapsto b_1;\\
\alpha_2\colon& a_1\mapsto a_1b_1a_1^{-1},\ b_1\mapsto a_1^{-1};\\
\alpha_3\colon& a_1\mapsto a_1,\ b_1\mapsto b_1a_1;\\
\alpha_4\colon& a_1\mapsto b_1^{-1},\ b_1\mapsto b_1a_1b_1^{-1}.
\end{aligned}
\end{equation*}
Since $\mathbb Z_n$ is abelian, the automorphisms
$\alpha_i$, $i=1,2,3,4$, induce the following
coordinate transformations:
\begin{equation}\label{aut:maltsev}
\begin{aligned}
\alpha^*_1\colon& \bar{a}_1\mapsto \bar{a}_1+\bar{b}_1,\ \bar{b}_1\mapsto \bar{b}_1;\\
\alpha^*_2\colon& \bar{a}_1\mapsto \bar{b}_1,\ \bar{b}_1\mapsto -\bar{a}_1;\\
\alpha^*_3\colon& \bar{a}_1\mapsto \bar{a}_1,\ \bar{b}_1\mapsto \bar{b}_1+\bar{a}_1;\\
\alpha^*_4\colon& \bar{a}_1\mapsto -\bar{b}_1,\ \bar{b}_1\mapsto \bar{a}_1.
\end{aligned}
\end{equation}

Note that the subgroup $\langle\alpha_1,\alpha_2\rangle$
of $\operatorname{Aut}(F_2)$, where $F_2$ is the free
group generated by $a_1$ and $b_1$, coincides with the
subgroup of all automorphisms fixing the commutator
$[a_1,b_1]$; see~\cite{BurnsEdmundsFarouqi1976,Malcev1962}.

For $j=1,\ldots,\gamma-1$, define the automorphism
$\beta_j\in\autp{\Gamma}$, corresponding to
$\mathfrak{S}_j$ in
\cite[Table~1, p.~1658]{BroughtonWootton2007},
by
\begin{equation*}
	\begin{aligned}
		\beta_j\colon&
		a_j\mapsto a_{j+1},\quad
		b_j\mapsto b_{j+1},\\
		&
		a_{j+1}\mapsto d_{j+1}^{-1}a_jd_{j+1},\quad
		b_{j+1}\mapsto d_{j+1}^{-1}b_jd_{j+1},
	\end{aligned}
\end{equation*}
where $d_{j+1}=[a_{j+1},b_{j+1}]$.

Observe that
$\langle\beta_1,\ldots,\beta_{\gamma-1}\rangle
\leq\autp{\Gamma}$
is isomorphic to the braid group $\mathcal{B}_\gamma$~\cite[Section~3.7]{MKS76}.

Since $\mathbb Z_n$ is abelian, these automorphisms
induce the following coordinate transformations:
\begin{equation}\label{aut:braid}
	\begin{aligned}
		\beta_j^*\colon&
		\bar a_j\mapsto\bar a_{j+1},\quad
		\bar b_j\mapsto\bar b_{j+1},\\
		&
		\bar a_{j+1}\mapsto\bar a_j,\quad
		\bar b_{j+1}\mapsto\bar b_j.
	\end{aligned}
\end{equation}

If $\gamma\geq 2$ and $r\geq 0$, define the automorphisms
$\omega_i\in\autp{\Gamma}$ by
\begin{equation*}
	\begin{aligned}
		\omega_i\colon&
		x_i\mapsto a_2x_ia_2^{-1},
		&& i=1,\ldots,r,\ (\text{applies if } r\ne 0),\\
		&
		a_1\mapsto a_2a_1,\quad
		a_2\mapsto b_1a_2b_1^{-1},\\
		&
		b_2\mapsto a_2b_2a_2^{-1}b_1^{-1},\\
		&
		a_j\mapsto a_2a_ja_2^{-1},\quad
		b_j\mapsto a_2b_ja_2^{-1},
		&& j=3,\ldots,\gamma.
	\end{aligned}
\end{equation*}

Since $\mathbb Z_n$ is abelian, every automorphism
$\omega_i$ induces the same coordinate transformation,
corresponding to $\mathfrak{U}_3$ in
\cite[p.~397]{Harvey1971}:
\begin{equation}\label{aut:omega}
	\omega_i^*\colon
	\bar a_1\mapsto\bar a_1+\bar a_2,\quad
	\bar b_2\mapsto\bar b_2-\bar b_1.
\end{equation}

For $1\leq i\leq\gamma$ and $1\leq j\leq r$,
define the automorphisms
$A_{i,j},B_{i,j}\in\autp{\Gamma}$
as follows (see \cite[Section~2.3, Table~3]{BroughtonWootton2007}).

Let
\[
w_{i,j}=
\prod_{k=i+1}^{\gamma}[a_k,b_k]
\prod_{k=1}^{j-1}x_k,
\]
and set
\[
\begin{aligned}
	u_{i,j}&=b_i a_i^{-1}b_i^{-1}w_{i,j},
	&v_{i,j}&=u_{i,j}^{-1}b_i u_{i,j},\\
	p_{i,j}&=a_i^{-1}b_i^{-1}w_{i,j},
	&q_{i,j}&=p_{i,j}^{-1}a_i^{-1}p_{i,j}.
\end{aligned}
\]

Define
\begin{equation*}
	\begin{aligned}
		A_{i,j}\colon\quad&
		a_i\mapsto a_i u_{i,j}x_j u_{i,j}^{-1},
		\quad x_j\mapsto v_{i,j}x_jv_{i,j}^{-1},\\
		B_{i,j}\colon\quad&
		b_i\mapsto b_i p_{i,j}x_j p_{i,j}^{-1},
		\quad x_j\mapsto q_{i,j}x_jq_{i,j}^{-1}.
	\end{aligned}
\end{equation*}

Since $\mathbb Z_n$ is abelian, these automorphisms
induce the following coordinate transformations:
\begin{equation}\label{aut:AB}
	\begin{aligned}
		A_{i,j}^*\colon\quad&
		\bar a_i\mapsto\bar a_i+\bar x_j,\\
		B_{i,j}^*\colon\quad&
		\bar b_i\mapsto\bar b_i+\bar x_j.
	\end{aligned}
\end{equation}
Most of the automorphisms discussed above, or their
induced transformations in the abelian case, can also
be found in \cite[pp.~396--397]{Harvey1971}.

For $r>1$, define the automorphism $\delta_j\in\autp{\Gamma}$ for $j=1,\ldots,r-1$ by setting
\begin{equation*}
	\begin{aligned}
		x_j\to x_{j+1},\quad x_{j+1}\to x_{j+1}^{-1}x_jx_{j+1},
	\end{aligned}
\end{equation*}
provided $|x_j|=|x_{j+1}|$. Observe that
$\langle \delta_j\colon 1\leq j<r,\ m_j=m_{j+1}\rangle
\leq\autp{\Gamma}$
is isomorphic to a subgroup of the braid group~$\mathcal{B}_r$~\cite{chow2002algebraical, MKS76}.

The automorphisms $\delta_j$ correspond to the
automorphisms $\mathfrak{T}_j^{-1}$ in
\cite[Table~2, p.~1658]{BroughtonWootton2007}.
For $j=1,\ldots,r-1$ with $m_j=m_{j+1}$,
they induce the following coordinate transformations:
\begin{equation}\label{aut:braidel}
	\delta_j^*\colon
	\bar{x}_j\mapsto\bar{x}_{j+1},\quad
	\bar{x}_{j+1}\mapsto\bar{x}_j.
\end{equation}

The automorphisms \(\delta_j\) generate all permutations of the elliptic coordinates that preserve their orders. We now describe this permutation group explicitly. Denote by $\mathcal P_\Gamma$
the partition of $\{1,\ldots,r\}$ defined by
$i\sim j$ if and only if $m_i=m_j$. Suppose that $\mathcal P_\Gamma$ has $\ell\geq 1$
parts. Since $m_1\leq\cdots\leq m_r$, there exist
integers
\[
0=r_0<r_1<\cdots<r_\ell=r
\]
such that
\[
\mathcal P_\Gamma(j)
=\{r_{j-1}+1,\ldots,r_j\},
\qquad j=1,\ldots,\ell.
\]

A permutation $\alpha\in\symg{r}$ is called
$\mathcal P_\Gamma$-invariant if
\[
\alpha(\mathcal P_\Gamma(j))
=\mathcal P_\Gamma(j),
\qquad j=1,\ldots,\ell.
\]
The set of all $\mathcal P_\Gamma$-invariant
permutations forms a subgroup
$\symg{\mathcal P_\Gamma,r}\leq\symg{r}$,
isomorphic to
\[
\prod_{j=1}^{\ell}\symg{\mathcal P_\Gamma(j)}.
\]

The following result, proved in
\cite[Corollary~4.3]{KNS}, is of key importance.

\begin{theorem}\label{thm:sym(P,r)}
	Let $\Gamma$ be a Fuchsian group of planar
	signature and let $\grp{G}$ be a finite abelian group.
	Then the action of $\autp{\Gamma}$ on
	$\Epi{\Gamma,\grp G}$ is induced by the action
	of $\symg{\mathcal P_\Gamma,r}$ permuting
	the elliptic coordinates according to
	\[
	\bar x_i\mapsto\bar x_{\alpha(i)},
	\qquad i=1,\ldots,r,
	\]
	where $\alpha\in\symg{\mathcal P_\Gamma,r}$.
\end{theorem}

\subsection{Selected Number-Theoretic Results}
The multiplicative order of a unit $v\in\mathbb Z_n^*$
is denoted by $\|v\|_n$, while the additive order
of $w\in\mathbb Z_n$ is denoted by $|w|_n$.
The subscript $n$ is omitted whenever the ambient
group is clear from the context.

In what follows, we consider the action of $\mathbb{Z}_n^*$ on the units of $\mathbb{Z}_d$, where $d\mid n$, and its induced action on certain cosets of subgroups of $\mathbb{Z}_n$. 

\begin{lemma}\label{prop:(Zn,Zm)}
    Let $n, d$ be positive integers such that $d$ divides $n$. The group $\mathbb{Z}_n^*$ acts on $\mathbb{Z}_d^*$  by multiplication, $a \cdot x \equiv ax \pmod d$, and the action is transitive.
\end{lemma} 
\begin{proof}
	Consider the ring epimorphism
	$\varrho\colon(\mathbb{Z}_n;+,\cdot)\to
	(\mathbb{Z}_d;+,\cdot)$
	given by $x\mapsto x\pmod{d}$.
	Then $\mathbb{Z}_n^*$ acts on $\mathbb{Z}_d$
	via the epimorphism $\varrho$ taking
	$x\mapsto cx\pmod{d}$, $x\in\mathbb{Z}_d$.
	The restriction $\varrho|_{\mathbb{Z}_n^*}$
	determines an epimorphism between the groups
	of units $\mathbb{Z}_n^*\to\mathbb{Z}_d^*$,
	thus the action is well defined.
	
	To verify surjectivity, let
	$x\in\mathbb{Z}_d^*$.
	For each prime divisor $p$ of $n$ such
	that $p\nmid d$, choose a nonzero residue
	$a_p\pmod p$.
	Since these primes are coprime to $d$,
	the Chinese remainder theorem guarantees
	the existence of an integer $a$ satisfying
	\[
	a\equiv x\pmod d,\qquad
	a\equiv a_p\pmod p
	\]
	for every such prime $p$.
	As $\gcd(x,d)=1$, no prime divisor of
	$n$ divides $a$. Hence $\gcd(a,n)=1$,
	and therefore $a\in\mathbb{Z}_n^*$ and $\varrho|_{\mathbb{Z}_n^*}$ is surjective.
	
	Both $\mathbb{Z}_n^*$ and $\mathbb{Z}_d^*$
	are multiplicative groups.
	Hence both the actions
	$(\mathbb{Z}_n^*,\mathbb{Z}_n^*)$
	and $(\mathbb{Z}_d^*,\mathbb{Z}_d^*)$
	are transitive.
	Therefore the action
	$(\mathbb{Z}_n^*,\mathbb{Z}_d^*)$
	is transitive as well.
\end{proof}

\begin{corollary}\label{cor:cosets}
	For a divisor $d\mid n$, the group of units
	$\mathbb{Z}_n^*$ acts transitively on the set of
	cosets $\{x+\langle d\rangle;\ \gcd(x,d)=1\}$
	taking $x+\langle d\rangle\mapsto cx+\langle d\rangle$,
	$c\in\mathbb{Z}_n^*$.
\end{corollary}

We next introduce some arithmetic functions and identities that will be used in the enumeration formulas below. Denote by $\mu(n)$, $\phi(n)$ and $\Phi(x,n)$ the Möbius, Euler and von Sterneck functions, respectively. The relationship between them is given by the formula

\begin{equation}\label{Vonsterneck}
    \Phi(x,n)=\frac{\phi(n)}{\phi\!\left(\dfrac{n}{\gcd(x,n)}\right)}\,\mu\!\left(\dfrac{n}{\gcd(x,n)}\right),
\end{equation}
where $\gcd(x,n)$ denotes the greatest common divisor of $x$ and $n$. It was shown by Hölder that $\Phi(x,n)$ coincides with the Ramanujan sum

\begin{equation}
c_n(x)=\sum_{\substack{1\le k\le n\\ (k,n)=1}}\exp\!\left(\frac{2\pi \mathrm{i} kx}{n}\right)=\Phi(x,n).
\end{equation}
For the proof, see e.g.~Apostol~\cite[p.164]{Apostol} and~\cite{NicolVandiver}.

We first recall a known formula for the number of order-preserving epimorphisms onto a cyclic group, obtained by Mednykh and Nedela~\cite{mednykh2006enumeration}. The \emph{Jordan totient function} $\phi_k(n)$ of order $k$ is defined by
\[
\phi_k(n)=\sum_{d\mid n}\mu\left(\frac{n}{d}\right)d^k.
\]

\begin{theorem}{\rm \cite[Proposition 4.2]{mednykh2006enumeration}}\label{epinumber} Let $\Gamma$ be a Fuchsian group of signature $(\gamma;m_1,\ldots,m_r)$, where $r\geq1$. Denote by $m=\lcm(m_1,\ldots,m_r)$ the least common multiple of $m_1,\ldots,m_r$ and let $m|n$.
Then the number of order-preserving epimorphisms of the group $\Gamma$ onto the cyclic group $\mathbb{Z}_n$ is given by the formula $$|\Epi{\grp{\Gamma},{\mathbb Z}_n}|=m^{2\gamma}\phi_{2\gamma}(n/m)E(m_1,m_2,\dots,m_r),$$
where $$E(m_1,m_2,\dots,m_r)=\frac{1}{m}\sum_{k=1}^m\Phi(k,\,m_1)\cdot
\Phi(k,\,m_2) \ldots \Phi(k,\,m_r).$$ If $\Gamma$ is a surface group of genus $\gamma$, then $|\Epi{\grp{\Gamma},{\mathbb Z}_n}|=\phi_{2\gamma}(n).$
\end{theorem}

The preceding formula counts order-preserving epimorphisms onto a cyclic group. To enumerate their topological equivalence classes, however, we need a more refined counting result. 

The following theorem, due to Bibak et al.~\cite{Bibaketal2017}, provides an explicit formula for the number of solutions of a linear congruence with prescribed greatest common divisors. It will be a key ingredient in our enumeration.
\begin{theorem}[{\cite[Theorem~3.6]{Bibaketal2017}}]
	\label{prop:Hungarians}
	Let $n,k\geq1$ be integers, let
	$a_1,\ldots,a_k,b\in\mathbb Z$, and let
	$w_1,\ldots,w_k$ be positive divisors of $n$.
	The number of solutions $(x_1,\ldots,x_k)\in\mathbb Z_n^k$
	of the linear congruence
	\[
	a_1x_1+\cdots+a_kx_k\equiv b\pmod n,
	\]
	satisfying $\gcd(x_i,n)=w_i$ for $i=1,\ldots,k$,
	is given by
	\begin{equation}\label{eq:linconguence}
		N_n(b;a_1,w_1,\ldots,a_k,w_k)
		=
		\frac{1}{n}
		\left(\prod_{i=1}^{k}\phi\left(\frac{n}{w_i}\right)\right)
		\sum_{d\mid n}c_d(b)
		\prod_{i=1}^{k}
		\frac{
			\mu\left(\frac{d}{\gcd(a_iw_i,d)}\right)
		}{
			\phi\left(\frac{d}{\gcd(a_iw_i,d)}\right)
		}.
	\end{equation}
\end{theorem}

\section{Reduction to an Algebraic Enumeration Problem}
\label{sec:redplanar}

\noindent{}In this section, we reduce the problem of
enumerating equivalence classes of cyclic actions
on Riemann surfaces to a purely algebraic enumeration
problem. We first settle the case of free actions and then
establish the reduction for signatures with $r\geq1$. More precisely, for a Fuchsian group $\Gamma$
of signature $(\gamma;m_1,\ldots,m_r)$, we show that
the enumeration of equivalence classes of
order-preserving epimorphisms from $\Gamma$ onto
$\mathbb{Z}_n$ reduces to the enumeration of orbits
of order-preserving epimorphisms from an abstract
planar group $\Theta(0;m_1,\ldots,m_r)$ onto
$\mathbb{Z}_m$, where $m=\lcm(m_1,\ldots,m_r)$,
under the action of
$\mathbb{Z}_m^*\times\symg{\mathcal{P}_\Gamma,r}$. The former factor $\mathbb{Z}^*_m$ acts entry wise by simultaneous multiplication of the elements of the vector.
The latter factor acts by permuting the indices
of the images of the elliptic generators while
preserving the corresponding periods.

The following proposition is a modified version
of Harvey's theorem~\cite[Theorem 14]{Harvey1971}.
In what follows, for $x\in\Gamma$ and
$\eta\in\Epi{\Gamma,\mathbb{Z}_n}$,
we write $\bar{x}=\eta(x)$.

\begin{proposition}\label{thm:harveyModification}
	Let $\Gamma$ be a Fuchsian group with signature
	$(\gamma; m_1, m_2, \dots, m_r)$, $\gamma \ge 1$,
	and $\Epi{\Gamma,\mathbb{Z}_n}\neq \emptyset$.
	Then every orbit of the action of $\mathrm{Aut}^+(\Gamma)$
	on $\Epi{\Gamma,\mathbb{Z}_n}$ contains a representative
	of the form $(0, b_1, 0, \dots, 0; y_1, y_2, \dots, y_r)$,
	where $|y_i| = m_i$ for $1 \le i \le r$.
	Moreover, one can choose $b_1 = 0$ if
	$n = \lcm(m_1, \dots, m_r)$, and $b_1 = 1$ otherwise.
\end{proposition}

\begin{proof} Throughout this paper, we adopt the convention
	that $\lcm(\emptyset)=1$.
We establish the proposition through a sequence of claims.

\medskip
\noindent
\emph{Claim 1.}
If both $\bar{a}_1$ and
	$\bar{b}_1$ are non-zero, then there exists a transformation
	taking $(\bar{a}_1,\bar{b}_1)$ to $(0,d)$, where
	$d=\gcd(\bar{a}_1,\bar{b}_1)$, and leaving all other
	images unchanged.
	
\smallskip
\noindent
\emph{Proof of Claim 1.}
We identify the elements of $\mathbb Z_n$ with
their least non-negative integer representatives.
First, suppose that $\bar b_1\geq\bar a_1>0$.
The case $\bar a_1>\bar b_1>0$
is treated analogously.

By the division algorithm, there exist integers
$q\geq 1$ and $0\leq t<\bar{a}_1$ such that
$\bar{b}_1=q\bar{a}_1+t$.
The transformations defined in (\ref{aut:maltsev}) give
\[
	(\bar{a}_1,\bar{b}_1)
	\xmapsto{\alpha_2^*}
	(\bar{b}_1,-\bar{a}_1)
	\xmapsto{(\alpha_1^*)^q}
	(\bar{b}_1-q\bar{a}_1,-\bar{a}_1)
	\xmapsto{\alpha_4^*}
	(\bar{a}_1,t).
\]
Thus, one step of the Euclidean algorithm is realised
by a composition of the given automorphisms.
Repeating this procedure, and interchanging the
coordinates when necessary, we obtain either
$(d,0)$ or $(0,d)$, where
$d=\gcd(\bar{a}_1,\bar{b}_1)$.
If the procedure terminates at $(d,0)$,
applying $\alpha_4^*$ gives $(0,d)$.

All the transformations involved fix the images
of the remaining generators.
\hfill$\diamond$

\medskip
\noindent
\emph{Claim 2.}
There exists a transformation of
$\eta\in\Epi{\Gamma,\mathbb{Z}_n}$
taking $\bar{a}_i\mapsto 0$ for
$i=1,\ldots,\gamma$, while leaving
the images of the elliptic generators unchanged.

\smallskip
\noindent
\emph{Proof of Claim 2.}
The transformations $\beta_j^*$ defined in
(\ref{aut:braid}) interchange the pairs
$(\bar{a}_j,\bar{b}_j)$ and
$(\bar{a}_{j+1},\bar{b}_{j+1})$,
for $j=1,\ldots,\gamma-1$.
Thus, they generate the action of the symmetric
group $\operatorname{Sym}(\gamma)$ on the hyperbolic pairs.

Suppose that $\bar{a}_i\neq 0$ for some $i$.
By permuting the pairs, we may assume that $i=1$.
If $\bar{b}_1=0$, applying $\alpha_4^*$ gives
$\bar{a}_1=0$. Otherwise, we apply Claim 1.
Repeating this procedure for the remaining pairs,
we obtain $\bar{a}_i=0$ for all
$i=1,\ldots,\gamma$, while the images of the
elliptic generators remain unchanged. 
Hence, after finitely many steps, we obtain a
representative of the form
$(0,d_1,0,d_2,\dots,0,d_\gamma;
y_1,\dots,y_r)$,
where $d_i$ is the greatest common divisor of
the original coordinates $\bar{a}_i$ and
$\bar{b}_i$.
\hfill$\diamond$

\medskip

\medskip
\noindent
\emph{Claim 3.}
Every orbit contains a representative of the form
$(0,d,0,\ldots,0;y_1,\ldots,y_r)$,
where all images of the elliptic generators
remain unchanged.

\begingroup
\renewcommand{\qedsymbol}{\ensuremath{\diamond}}
\smallskip
\noindent
\emph{Proof of Claim 3.}
By Claim 2, we may assume that the hyperbolic
coordinates have the form\\
$(0,d_1,0,d_2,\ldots,0,d_\gamma)$.

If all $d_i=0$, there is nothing to prove.
Otherwise, using the action of $\operatorname{Sym}(\gamma)$,
we may assume that $d_1$ is the smallest
positive value among $d_1,\ldots,d_\gamma$.
If there is another positive value, we may
assume that $d_2>0$.

Suppose that $d_2=qd_1+t$, where
$0\leq t<d_1$. Applying the transformation
$\omega^*$ defined in (\ref{aut:omega}), we obtain
\[
(\omega^*)^q(0,d_1,0,d_2)
=(0,d_1,0,t).
\]
If $t>0$, we interchange the two hyperbolic
pairs and repeat the procedure.
By the Euclidean algorithm, we eventually
obtain
\[
(0,\gcd(d_1,d_2),0,0).
\]

Repeating this reduction with the remaining
non-zero hyperbolic coordinates, we obtain
a representative of the form
$(0,d,0,\ldots,0;y_1,\ldots,y_r)$,
where
\[
d=\gcd(d_1,\ldots,d_\gamma)
=\gcd(\bar a_1,\bar b_1,\ldots,
\bar a_\gamma,\bar b_\gamma).\qedhere
\] 
\endgroup

\medskip
If $r=0$, then Claim 3 gives a representative
of the form $(0,d,0,\ldots,0)$. Recall that the automorphism $\omega$ is applicable even in this case.
Since $\eta$ is surjective, $\gcd(d,n)=1$.
The natural action of $\mathrm{SL}_2(\mathbb Z)$
on $\mathbb Z_n^2$ is transitive on vectors
whose coordinates generate $\mathbb Z_n$.
Consequently, an orientation-preserving
automorphism of $\Gamma$ takes this representative
to $(0,1,0,\ldots,0)$.
Thus, the proposition holds for $r=0$.
In what follows, we assume $r\geq 1$.

Suppose that $n=\lcm(m_1,\ldots,m_r)$.
By Claim 3, every orbit contains a representative
of the form
\[(0,d,0,\ldots,0;y_1,\ldots,y_r).\]
Since the elements $y_1,\ldots,y_r$ have orders
$m_1,\ldots,m_r$, respectively, they generate
a subgroup $\langle y_1,\ldots,y_r\rangle \leq \mathbb Z_n$ of order
$\lcm(m_1,\ldots,m_r)=n$.
Consequently, there exist integers
$c_1,\ldots,c_r$ such that
\[
d+c_1y_1+\cdots+c_ry_r=0
\quad\text{in }\mathbb Z_n.
\]

The transformation $B_{1,j}^*$ takes
$d\mapsto d+y_j$, for $j=1,\ldots,r$,
and fixes all the other coordinates.
Applying suitable powers of these transformations,
we obtain a representative of the form
$(0,\ldots,0;y_1,\ldots,y_r)$.

It remains to consider the case
$n>\lcm(m_1,\ldots,m_r)$.
Set
\[
k=\frac{n}{\lcm(m_1,\ldots,m_r)}.
\]
Since the elements $y_1,\ldots,y_r$ have orders
$m_1,\ldots,m_r$, respectively, they generate
the subgroup
\(
\langle y_1,\ldots,y_r\rangle
=\langle k\rangle\leq\mathbb Z_n.
\)
By Claim 3, every orbit contains a representative
of the form
$(0,d,0,\ldots,0;y_1,\ldots,y_r)$.
The transformations $A_{1,j}^*$ take
$\bar a_1\mapsto\bar a_1+y_j$ and fix
all the other coordinates.
Hence, applying suitable powers of these
transformations, we obtain a representative
of the form
$(k,d,0,\ldots,0;y_1,\ldots,y_r)$.

We claim that $\gcd(k,d)=1$.
Suppose, to the contrary, that
$g=\gcd(k,d)>1$.
Since $g$ divides both $k$ and $d$, and
each $y_j$ belongs to $\langle k\rangle$,
all the images of the generators of $\Gamma$
belong to the proper subgroup
$\langle g\rangle<\mathbb Z_n$.
This contradicts the surjectivity of $\eta$.
Therefore, $\gcd(k,d)=1$. Since $k>1$, it follows that $d\neq 0$.

By Claim 1, there exists a transformation
taking $(k,d)$ to $(0,1)$, while leaving
all the other coordinates unchanged.
Thus, every orbit contains a representative
of the form
$(0,1,0,\ldots,0;y_1,\ldots,y_r)$,
which completes the proof.\qed
\end{proof}

\begin{corollary}{\rm\cite[Theorem 14]{Harvey1971}}\label{cor:Harvey}
    Let $\Gamma$ be the surface group of genus $\gamma\geq 1$, and \mbox{$\Epi{\Gamma,\mathbb{Z}_n}\neq\emptyset$}. Then there is exactly one equivalence class of cyclic actions determined by $\Epi{\Gamma,\mathbb{Z}_n}$.
\end{corollary}

\begin{proof}
	By Proposition~\ref{thm:harveyModification},
	every order-preserving epimorphism from $\Gamma$
	onto $\mathbb Z_n$ is equivalent to the one
	represented by $(0,1,0,\ldots,0)$.
	Hence there is exactly one equivalence class.
\end{proof}

\begin{theorem}[Geometric--algebraic correspondence]\label{thm:correspond}
	Let $\Gamma$ be a Fuchsian group with signature\\
	$(\gamma;m_1,\ldots,m_r)$, where $\gamma\geq1$ and $r\geq1$.
	Put $m=\lcm(m_1,\ldots,m_r)$, suppose that $m\mid n$,
	and let $\mathcal P$ be the partition of $\{1,\ldots,r\}$
	determined by equality of the periods $m_i$.
	Set $\Theta=\Theta(0;m_1,\ldots,m_r)$.
	Let $H=\langle n/m\rangle\leq\mathbb Z_n$ and define
	\[
	\varphi:H\longrightarrow\mathbb Z_m,
	\qquad \varphi((n/m)t)=t\pmod m.
	\]
	Then the assignment
	\[
	\Psi:[\eta]\longmapsto
	\bigl[(\varphi(\eta(x_1)),\ldots,
	\varphi(\eta(x_r)))\bigr]
	\]
	induces a well-defined bijection
	\[
	\Psi:
	\frac{\Epi{\Gamma,\mathbb Z_n}}
	{\mathbb Z_n^*\times\mathrm{Aut}^+(\Gamma)}
	\longrightarrow
	\frac{\Epi{\Theta,\mathbb Z_m}}
	{\mathbb Z_m^*\times\mathrm{Sym}(\mathcal P,r)}.
	\]
	Here $x_1,\ldots,x_r$ denote the elliptic generators
	in the standard presentation of $\Gamma$.
\end{theorem}

\begin{proof}
	By Proposition~\ref{thm:harveyModification}, every
	$\mathrm{Aut}^+(\Gamma)$-equivalence class of
	order-preserving epimorphisms $\Gamma\to\mathbb Z_n$
	contains a representative of the form
	$(0,b_1,0,\ldots,0;\bar x_1,\ldots,\bar x_r)$,
	where $b_1=0$ if $n=m$ and $b_1=1$ if $n>m$.
	The normalization leaves all elliptic images unchanged.
	
	The group $H$ is the unique subgroup of order $m$ in
	$\mathbb Z_n$. Since $\eta(x_i)$ has order $m_i\mid m$,
	every elliptic image belongs to $H$. Moreover, the
	subgroup generated by these images has order
	$\lcm(m_1,\ldots,m_r)=m$, and hence equals $H$.
	The elliptic relation in the presentation of $\Gamma$
	gives $\sum_i\eta(x_i)=0$. Thus the tuple
	$(\varphi(\eta(x_1)),\ldots,\varphi(\eta(x_r)))$
	satisfies the defining relations of $\Theta$, has the
	prescribed element orders, and generates $\mathbb Z_m$.
	It therefore represents an element of
	$\Epi{\Theta,\mathbb Z_m}$.
	
	We show that $\Psi$ is independent of the representative.
	As established by the transformations $\delta_j^*$ defined by~\eqref{aut:braidel}, the action of
	$\mathrm{Aut}^+(\Gamma)$ on elliptic images in an
	abelian target induces precisely the permutations
	preserving the periods, namely $\mathrm{Sym}(\mathcal P,r)$.
	Furthermore, by Lemma~\ref{prop:(Zn,Zm)} and
	Corollary~\ref{cor:cosets}, reduction modulo $m$
	induces a surjective homomorphism
	\[
	\rho:\mathbb Z_n^*\longrightarrow\mathbb Z_m^*,
	\qquad \rho(u)=u\pmod m.
	\]
	For $u\in\mathbb Z_n^*$ and $h\in H$ we have
	$\varphi(uh)=\rho(u)\varphi(h)$.
	Consequently, equivalent epimorphisms of $\Gamma$
	determine elliptic image vectors in the same orbit
	under $\mathbb Z_m^*\times\mathrm{Sym}(\mathcal P,r)$.
	This proves that $\Psi$ is well defined.
	
	To prove surjectivity, let
	$(y_1,\ldots,y_r)$ represent an element of
	$\Epi{\Theta,\mathbb Z_m}$ and put
	$\bar x_i=\varphi^{-1}(y_i)\in H$.
	These elements have orders $m_i$ and satisfy
	$\sum_i\bar x_i=0$ in $\mathbb Z_n$.
	Since $\gamma\geq1$, assign $1\in\mathbb Z_n$
	to one hyperbolic generator and $0$ to all the others.
	Together with the prescribed elliptic images, this
	defines an order-preserving epimorphism
	$\eta:\Gamma\to\mathbb Z_n$ whose image under
	$\Psi$ is the orbit of $(y_1,\ldots,y_r)$.
	
	Finally, suppose $\Psi([\eta])=\Psi([\eta'])$.
	The corresponding elliptic image vectors differ by
	an element of $\mathbb Z_m^*\times
	\mathrm{Sym}(\mathcal P,r)$.
	Every such permutation of elliptic images is induced
	by an orientation-preserving automorphism of $\Gamma$,
	as established in Section~\ref{sec:preliminaries},
	and every unit of $\mathbb Z_m^*$ lifts through $\rho$
	to a unit of $\mathbb Z_n^*$.
	After applying the corresponding automorphisms,
	$\eta$ and $\eta'$ therefore have identical elliptic
	images. Proposition~\ref{thm:harveyModification}
	normalizes both without changing these images, and
	their normalized hyperbolic coordinates coincide.
	Hence $[\eta]=[\eta']$, proving injectivity.
\end{proof}

\begin{remark}\label{rem:spheric}
	Consider the signature $(1;2,2)$, realized by
	an action of $\mathbb Z_2$ on a surface of genus $2$.
	More generally, for every $\gamma\geq1$ and $m\geq2$,
	the hyperbolic signature $(\gamma;m,m)$ is realized
	by an action of $\mathbb Z_m$ on a surface of genus
	$g=m\gamma$, as follows from the existence of an
	order-preserving epimorphism and the
	Riemann--Hurwitz formula.
	
	In contrast, the corresponding formal planar
	signature $(0;m,m)$ is not hyperbolic and therefore
	admits no Fuchsian realization. Nevertheless,
	the associated abstract group
	\[
	\Theta(0;m,m)=
	\langle x_1,x_2\mid
	x_1^m=x_2^m=x_1x_2=1\rangle
	\cong\mathbb Z_m
	\]
	admits order-preserving epimorphisms onto
	$\mathbb Z_m$, all represented by $(u,-u)$,
	where $u\in\mathbb Z_m^*$.
	These epimorphisms form a single orbit under
	$\mathbb Z_m^*\times\mathrm{Sym}(\mathcal P,2)$.
	Hence, by Theorem~\ref{thm:correspond}, there is
	exactly one topological equivalence class of
	cyclic actions with signature $(\gamma;m,m)$
	and acting cyclic group of order $m$.
\end{remark}

\begin{theorem}[Reduction to planar signatures]
	\label{thm:Harvey+NedelaGupta1}
	Under the assumptions and notation of
	Theorem~\ref{thm:correspond},
	$\Epi{\Gamma,\mathbb Z_n}=\emptyset$ if and only if
	$\Epi{\Theta,\mathbb Z_m}=\emptyset$.
	Moreover,
	\begin{equation}\label{reduction}
		\left|
		\frac{\Epi{\Gamma,\mathbb Z_n}}
		{\mathbb Z_n^*\times\mathrm{Aut}^+(\Gamma)}
		\right|
		=
		\left|
		\frac{\Epi{\Theta,\mathbb Z_m}}
		{\mathbb Z_m^*\times\mathrm{Sym}(\mathcal P,r)}
		\right|.
	\end{equation}
\end{theorem}

\begin{proof}
	Both assertions follow immediately from the bijection
	in Theorem~\ref{thm:correspond}.
\end{proof}

\begin{remark}
Theorem~\ref{thm:Harvey+NedelaGupta1} shows that,
under its assumptions, the number of topological
equivalence classes is determined solely by the
orders of the elliptic generators, independently
of the genus of the quotient orbifold and the
order of the acting cyclic group.
Table~\ref{tab:cyclic-examples} illustrates
this result with selected examples taken from
the online catalogue~\cite{karaweb}.

\begin{table}[!ht]
	\centering
	\begingroup
	\small
	\setlength{\tabcolsep}{4pt}
	\renewcommand{\arraystretch}{1.05}
	
	\begin{minipage}[t]{0.49\textwidth}
		\centering
		\vspace{0pt}
		\begin{tabular}{@{}ccrr@{}}
			\toprule
			Group & Signature & \#Epi & \#Top\\
			\midrule
			$\mathbb Z_4$ & $(0;4^4)$ & 8 & 2\\
			$\mathbb Z_4$ & $(1;4^4)$ & 128 & 2\\
			$\mathbb Z_4$ & $(2;4^4)$ & 2048 & 2\\
			\midrule
			$\mathbb Z_5$ & $(0;5^4)$ & 52 & 3\\
			$\mathbb Z_5$ & $(1;5^4)$ & 1300 & 3\\
			$\mathbb Z_{10}$ & $(1;5^4)$ & 3900 & 3\\
			\midrule
			$\mathbb Z_5$ & $(0;5^6)$ & 820 & 5\\
			$\mathbb Z_5$ & $(1;5^6)$ & 20500 & 5\\
			\midrule
			$\mathbb Z_6$ & $(0;3^4,6^2)$ & 22 & 3\\
			$\mathbb Z_6$ & $(1;3^4,6^2)$ & 792 & 3\\
			\bottomrule
		\end{tabular}
	\end{minipage}%
	\hfill
	\begin{minipage}[t]{0.49\textwidth}
		\centering
		\vspace{0pt}
		\begin{tabular}{@{}ccrr@{}}
			\toprule
			Group & Signature & \#Epi & \#Top\\
			\midrule
			$\mathbb Z_7$ & $(0;7^3)$ & 30 & 2\\
			$\mathbb Z_7$ & $(1;7^3)$ & 1470 & 2\\
			$\mathbb Z_{14}$ & $(1;7^3)$ & 4410 & 2\\
			\midrule
			$\mathbb Z_7$ & $(0;7^4)$ & 186 & 4\\
			$\mathbb Z_7$ & $(1;7^4)$ & 9114 & 4\\
			\midrule
			$\mathbb Z_8$ & $(0;4,8,8)$ & 8 & 2\\
			$\mathbb Z_8$ & $(1;4,8,8)$ & 512 & 2\\
			$\mathbb Z_8$ & $(2;4,8,8)$ & 32768 & 2\\
			\midrule
			$\mathbb Z_8$ & $(0;8^4)$ & 64 & 4\\
			$\mathbb Z_8$ & $(1;8^4)$ & 4096 & 4\\
			\bottomrule
		\end{tabular}
	\end{minipage}
	
	\caption{\rule{0pt}{12pt}$\#\mathrm{Epi}=|\Epi{\Gamma,\mathbb Z_n}|$
		and $\#\mathrm{Top}$ is the number of
		topological equivalence classes.}
	\label{tab:cyclic-examples}
	\endgroup
\end{table}
\end{remark}

\begin{corollary}\label{cor:backtoharvey}
	Let $n\geq 2$, and let $\Gamma$ be a Fuchsian group
	with signature $\sigma=(\gamma;m_1,\dots,m_r)$,
	where $\gamma\geq 1$.
	If $r\leq 2$, then one of the following holds:
	\begin{enumerate}[(i)]
		\item $r=0$, $\Epi{\Gamma,\mathbb Z_n}\neq\emptyset$,
		and there is exactly one equivalence class.
		
		\item $r=1$, and
		$\Epi{\Gamma,\mathbb Z_n}=\emptyset$.
		
		\item $r=2$, $m_1\neq m_2$, and
		$\Epi{\Gamma,\mathbb Z_n}=\emptyset$.
		
		\item $r=2$, $m_1=m_2=m$, and
		$\Epi{\Gamma,\mathbb Z_n}\neq\emptyset$
		if and only if $m\mid n$.
		In this case, there is exactly one
		equivalence class.
	\end{enumerate}
\end{corollary}

\begin{proof}
	If $r=0$, then $\Gamma$ is a surface group
	of genus $\gamma\geq 1$.
	By Corollary~\ref{cor:Harvey}, there is exactly
	one equivalence class.
	Such epimorphisms exist since one hyperbolic
	generator can be mapped to $1\in\mathbb Z_n$
	and all remaining generators to $0$.
	
	Suppose $r=1$. Let $\bar{x}_1$ be the image
	of the elliptic generator under an epimorphism
	$\eta\in\Epi{\Gamma,\mathbb Z_n}$.
	Then Equation~\ref{sum:condition} gives
	$\bar{x}_1=0$, which is a contradiction.
	Thus, $\Epi{\Gamma,\mathbb Z_n}=\emptyset$.
	
	Now suppose $r=2$, and let $\bar{x}_1,\bar{x}_2$
	be the images of the elliptic generators under
	an epimorphism $\eta\in\Epi{\Gamma,\mathbb Z_n}$.
	Then $\bar{x}_1+\bar{x}_2=0$, which implies
	that $|\bar{x}_1|=|\bar{x}_2|$ and hence
	$m_1=m_2$.
	Therefore, $\Epi{\Gamma,\mathbb Z_n}=\emptyset$
	if $m_1\neq m_2$.
	
	Let $m_1=m_2=m$.
	If $m\nmid n$, the group $\mathbb Z_n$
	contains no element of order $m$, and hence
	$\Epi{\Gamma,\mathbb Z_n}=\emptyset$.
	
	If $m\mid n$, choose an element
	$\bar{x}\in\mathbb Z_n$ of order $m$.
	Then $(0,1,0,\dots,0;\bar{x},-\bar{x})$
	represents an order-preserving epimorphism
	in $\Epi{\Gamma,\mathbb Z_n}$.
	Thus, $\Epi{\Gamma,\mathbb Z_n}\neq\emptyset$.
	
	Put $\Theta=\Theta(0;m,m)$.
	By Theorem~\ref{thm:Harvey+NedelaGupta1},
	it suffices to count the equivalence classes
	of $\Epi{\Theta,\mathbb Z_m}$ under the action of
	$\mathbb Z_m^*\times\mathrm{Sym}(\mathcal P,2)$.
	
	Let $\eta_1,\eta_2\in\Epi{\Theta,\mathbb Z_m}$,
	represented by $(\bar{x}_1,\bar{x}_2)$
	and $(\bar{y}_1,\bar{y}_2)$, respectively.
	The defining relation of $\Theta$ gives
	$\bar{x}_2=-\bar{x}_1$ and
	$\bar{y}_2=-\bar{y}_1$.
	Since $\bar{x}_1$ and $\bar{y}_1$
	both have order $m$, there exists
	$u\in\mathbb Z_m^*$ such that
	$u\bar{x}_1=\bar{y}_1$.
	Consequently,
	$u\bar{x}_2=-u\bar{x}_1
	=-\bar{y}_1=\bar{y}_2$.
	Hence $\eta_1$ and $\eta_2$ are equivalent,
	and there is exactly one equivalence class
	of $\Epi{\Gamma,\mathbb Z_n}$ (see also Remark~\ref{rem:spheric}).
\end{proof}

Corollary~\ref{cor:backtoharvey} and its proof illustrate the connection with Harvey's existence conditions in Theorem~\ref{thm:harvey}. More generally, the relation $\bar{x}_1+\cdots+\bar{x}_r=0$ implies the elimination property, while the prescribed orders of the images of the elliptic generators yield the divisibility condition $m\mid n$. In the planar case, surjectivity forces $m=n$. If $m$ is even, reducing the corresponding relation in $\mathbb Z_m$ modulo $2$ yields Harvey's parity condition.

\section{Enumeration of Classes of Topological Equivalence}\label{sec:main}
\noindent{}In this section, we determine the number of
equivalence classes of $\Epi{\Gamma,\mathbb{Z}_n}$
under the action of $\mathbb{Z}_n^*\times\autp{\Gamma}$
for a Fuchsian group $\Gamma$ of signature
$(\gamma;m_1,\ldots,m_r)$.
Having settled the case of free actions in
Corollary~\ref{cor:Harvey}, in what follows we assume that $r\geq1$.
Set $m=\lcm(m_1,\ldots,m_r)$ and suppose that $m\mid n$,
with equality if $\gamma=0$. By Theorem~\ref{thm:Harvey+NedelaGupta1} for $\gamma\geq1$
and Theorem~\ref{thm:sym(P,r)} for $\gamma=0$,
this problem reduces to the enumeration of orbits of
order-preserving epimorphisms from the abstract group
$\Theta(0;m_1,\ldots,m_r)$ onto $\mathbb{Z}_m$.
For every order-preserving epimorphism
$\eta\colon\Theta\to\mathbb Z_m$, the images of the
canonical generators $x_1,\ldots,x_r$ of $\Theta$
satisfy
\[
|\eta(x_i)|=m_i,\qquad i=1,\ldots,r.
\]
Since the partition $\mathcal P_\Gamma$ is determined
solely by these periods, it is preserved under the
reduction to the abstract planar group.
Consequently, the reduced enumeration problem amounts
to counting the orbits of $\Epi{\Theta,\mathbb{Z}_m}$ under the action of
$\mathbb Z_m^*\times\symg{\mathcal P_\Gamma,r}$.
Let $\sigma=(0;m_1,\ldots,m_r)$, where
$2\leq m_1\leq\cdots\leq m_r$.
The partition $\mathcal P_\sigma$ of
$I=\{1,\ldots,r\}$, defined by
$i\sim j$ if and only if $m_i=m_j$,
coincides with $\mathcal P_\Gamma$ introduced earlier.
Since the periods are arranged in non-decreasing order,
each block of $\mathcal P_\sigma$
is an interval of consecutive integers.

From now on, unless otherwise stated, the integers
$m_1,\ldots,m_\ell$ denote the distinct periods of
$\sigma$, indexed by the blocks of $\mathcal P_\sigma$
rather than by the canonical generators.
We can thus write
$\sigma=(0;m_1^{q_1},\ldots,m_\ell^{q_\ell})$,
where $m_1<\cdots<m_\ell$ and
$(q_1,\ldots,q_\ell)$ is the multiplicity vector
of $\sigma$, with $\sum_{j=1}^{\ell}q_j=r$.
We denote by $\mathcal P_\sigma(j)$ the block
corresponding to the period $m_j$.
Its cardinality is $q_j$.
In this notation, $m=\lcm(m_1,\ldots,m_\ell)$.

For a permutation $\alpha\in\symg{\mathcal P_\sigma,r}$,
its cycle decomposition determines a partition
$\mathcal P_\alpha$ of $I$.
For two partitions $\mathcal P$ and $\mathcal Q$ of $I$,
we write $\mathcal P\preceq\mathcal Q$ if every block
of $\mathcal P$ is contained in a block of $\mathcal Q$.
Thus, $\mathcal P_\alpha\preceq\mathcal P_\sigma$,
and the cycles of $\alpha$ are contained in the
blocks of $\mathcal P_\sigma$.

For each $1\leq j\leq\ell$ and $1\leq s\leq q_j$,
denote by $c_{s,j}$ the number of cycles of length $s$
of $\alpha$ contained in $\mathcal P_\sigma(j)$.
The numbers of cycles of $\alpha$ within
$\mathcal P_\sigma(j)$ and in total are
\begin{equation}\label{eq:cycle-counts}
	\cyc{j,\alpha}=\sum_{s=1}^{q_j}c_{s,j},
	\qquad
	\cyc{\alpha}=\sum_{j=1}^{\ell}\cyc{j,\alpha}.
\end{equation}

Similarly, for any refinement
$\mathcal P\preceq\mathcal P_\sigma$,
let $c_{s,j}$ denote the number of blocks of size $s$
of $\mathcal P$ contained in $\mathcal P_\sigma(j)$.
The corresponding numbers of blocks within
$\mathcal P_\sigma(j)$ and in total are denoted by
\begin{equation}\label{eq:block-counts}
	\cyc{j,\mathcal P}
	=\sum_{s=1}^{q_j}c_{s,j},
	\qquad
	\cyc{\mathcal P}
	=\sum_{j=1}^{\ell}\cyc{j,\mathcal P}.
\end{equation}
In particular, for $\mathcal P=\mathcal P_\alpha$, we have
$\cyc{j,\mathcal P_\alpha}=\cyc{j,\alpha}$ and
$\cyc{\mathcal P_\alpha}=\cyc{\alpha}$.

Two refinements of $\mathcal P_\sigma$ are said to
be of the same type if they have the same multiplicities
$c_{s,j}$ for all $j$ and $s$.
In what follows, summation over
$\mathcal P\preceq\mathcal P_\sigma$
is understood as summation over the types of
refinements of $\mathcal P_\sigma$, each uniquely
determined by the non-negative integers $c_{s,j}$
satisfying
\begin{equation}\label{eq:refinement-types}
	\sum_{s=1}^{q_j}s\,c_{s,j}=q_j,
	\qquad j=1,\ldots,\ell.
\end{equation}

An epimorphism $\eta\in\Epi{\Theta,\mathbb Z_m}$
is represented by the tuple
$\eta=(\bar{x}_1,\ldots,\bar{x}_r)$.
The group $\mathbb Z_m^*$ acts on $\eta$ from the left,
while $\symg{\mathcal P_\sigma,r}$ acts from the right.
For $u\in\mathbb Z_m^*$ and
$\alpha\in\symg{\mathcal P_\sigma,r}$, these actions
are given by
\[
(u\cdot\eta)_i=u\bar{x}_i,
\qquad
(\eta\cdot\alpha)_i=\bar{x}_{\alpha(i)},\ i=1,\ldots,r.
\]
Here, permutations are composed according to the
convention $(\alpha\beta)(i)=\alpha(\beta(i))$.
Since these actions commute and $\mathbb Z_m^*$ is
abelian, they induce a right action of
$\mathbb Z_m^*\times\symg{\mathcal P_\sigma,r}$
given by
\[
\eta\cdot(u,\alpha)=u\cdot\eta\cdot\alpha.
\]

Recall that the orbit counting lemma reads as follows.

\begin{lemma}\label{orbit count}
	Let $G$ be a finite group acting on a finite set $X$,
	and let $\mathrm{Fix}(g)$ denote the set of elements
	of $X$ fixed by $g\in G$. Then the number of orbits
	is given by
	\[
	|X/G|=\frac{1}{|G|}\sum_{g\in G}|\mathrm{Fix}(g)|.
	\]
\end{lemma}

In our case, $X=\Epi{\Theta,\mathbb Z_m}$ and
$G=\mathbb Z_m^*\times\symg{\mathcal P_\sigma,r}$.
For $u\in\mathbb Z_m^*$ and
$\alpha\in\symg{\mathcal P_\sigma,r}$, we have
\[
\mathrm{Fix}(u,\alpha)
=\{\eta\in\Epi{\Theta,\mathbb Z_m}:
u\cdot\eta\cdot\alpha=\eta\}.
\]
Thus, by Lemma~\ref{orbit count},
\begin{equation}\label{eq:burnside-enumeration}
\left|
\frac{\Epi{\Theta,\mathbb Z_m}}
{\mathbb Z_m^*\times\symg{\mathcal P_\sigma,r}}
\right|
=
\frac{1}{\phi(m)\prod_{j=1}^{\ell}q_j!}
\sum_{\alpha\in\symg{\mathcal P_\sigma,r}}
\sum_{u\in\mathbb Z_m^*}
|\mathrm{Fix}(u,\alpha)|.
\end{equation}

For convenience, we compute
$|\mathrm{Fix}(u^{-1},\alpha)|$ rather than
$|\mathrm{Fix}(u,\alpha)|$, since
\[
\mathrm{Fix}(u^{-1},\alpha)
=\{\eta\in\Epi{\Theta,\mathbb Z_m}:
u\cdot\eta=\eta\cdot\alpha\}.
\]

\begin{lemma}\label{lemma:Zn}
	Let $u\in\mathbb Z_m^*$,
	$\alpha\in\symg{\mathcal P_\sigma,r}$ and
	$\eta=(\bar{x}_1,\ldots,\bar{x}_r)
	\in\mathrm{Fix}(u^{-1},\alpha)$.
	Let $\|u\|=d\geq2$ and let $\alpha$ be of order $h$.
	Then the following hold:
	\begin{enumerate}[(i)]
		\item $d\mid h$.
		
		\item If $\alpha$ has a fixed point $i$ belonging to
		the block $\mathcal P_\sigma(t)$, then $m_t\mid(u-1)$.
		
		\item For a cycle $(i_1,\ldots,i_k)$ of $\alpha$,
		the corresponding images satisfy
		\[
		\bar{x}_{i_b}=u^{b-1}\bar{x}_{i_1}\pmod{m},
		\qquad b=1,\ldots,k,
		\]
		where $u^k\bar{x}_{i_1}\equiv\bar{x}_{i_1}\pmod m$.
		
		\item For any given cycle $(i_1,\dots,i_k)$
		of $\alpha$, there exists an index
		$1\leq t\leq\ell$ such that
		$|\bar{x}_{i_j}|=m_t$ for all $1\leq j\leq k$.
		In particular, $k$ is divisible by
		$\|u\|_{m_t}$.
	\end{enumerate}
\end{lemma}

\begin{proof}
	\hfill
	\begin{enumerate}[(i)]
		
		\item Since $u\cdot\eta=\eta\cdot\alpha$ and the two
		actions commute, we have
		$u^h\cdot\eta=\eta\cdot\alpha^h$.
		As $\alpha^h=1$, it follows that
		$u^h\cdot\eta=\eta$.
		This implies that
		$u^h\cdot\eta=\eta\cdot\alpha^h=\eta$.
		This means $u^h\bar{x}_i=\bar{x}_i$, i.e.,
		$(u^h-1)\bar{x}_i\equiv 0\pmod m$
		for all $1\le i\le r$.
		Therefore, $|\bar{x}_i|\mid(u^h-1)$
		for $1\leq i\leq r$.
		Since every distinct period $m_t$ occurs as the
		order of some $\bar{x}_i$, we have
		$m_t\mid(u^h-1)$ for every $1\leq t\leq\ell$.
		Since $m=\lcm(m_1,\ldots,m_\ell)$,
		we have $u^h\equiv 1\pmod m$.
		Hence, $d\mid h$.
		
		\item Let $i\in\mathcal P_\sigma(t)$ be a fixed point
		of $\alpha$, so $\bar{x}_i\alpha=\bar{x}_i$.
		Thus, $u\cdot\eta=\eta\cdot\alpha$ implies
		$u\bar{x}_i\equiv\bar{x}_i\pmod m$.
		Then $(u-1)\bar{x}_i\equiv 0\pmod m$.
		Since $|\bar{x}_i|=m_t$, we get $m_t\mid(u-1)$.
		
		\item Let $(i_1,i_2,\dots,i_k)$ be a cycle
		of $\alpha$, so that
		$\bar{x}_{i_b}\alpha=\bar{x}_{i_{b+1}}$
		for $1\le b\le k-1$ and
		$\bar{x}_{i_k}\alpha=\bar{x}_{i_1}$.
		Then $u\bar{x}_{i_1}=\bar{x}_{i_2}$,
		$u\bar{x}_{i_2}=\bar{x}_{i_3}$,
		and in general,
		$\bar{x}_{i_b}=u^{b-1}\bar{x}_{i_1}$.
		Since $\bar{x}_{i_k}\alpha=\bar{x}_{i_1}$,
		we also have
		$u\bar{x}_{i_k}=\bar{x}_{i_1}$.
		Substituting $\bar{x}_{i_k}=u^{k-1}\bar{x}_{i_1}$
		yields $u^k\bar{x}_{i_1}=\bar{x}_{i_1}$.
		
		\item The first part of (iv) follows from (iii)
		and from the fact that multiplication by a unit
		in $\mathbb Z_m$ preserves the additive order
		of elements.
		Now, by (iii),
		$u^k\bar{x}_{i_1}\equiv\bar{x}_{i_1}\pmod m$.
		Thus $(u^k-1)\bar{x}_{i_1}\equiv 0\pmod m$.
		Since $|\bar{x}_{i_1}|=m_t$
		for some $1\le t\le\ell$,
		$m_t\mid(u^k-1)$.
		This implies $u^k\equiv 1\pmod{m_t}$.
		Hence $\|u\|_{m_t}\mid k$.\qedhere
		
	\end{enumerate}
\end{proof}

\begin{corollary}
	Let $u \in \mathbb{Z}_{m}^{*}$ with $\|u\| \geq 2$,
	and let $\alpha \in \symg{\mathcal{P}_{\sigma}, r}$
	be of order $h$.
	Then $\mathrm{Fix}(u^{-1},\alpha) = \emptyset$
	if any of the following conditions holds:
	\begin{enumerate}[(i)]
		\item $\|u\| \nmid h$,

		\item there exists a cycle $(i_1,\dots,i_k)$
		of $\alpha$ contained in a block of
		$\mathcal{P}_{\sigma}$ corresponding to the
		period $m_t$, for some $1 \leq t \leq \ell$,
		such that $\|u\|_{m_t}\nmid k$.
	\end{enumerate}
\end{corollary}

\begin{proof}
	Assertion (i) follows directly from
	Lemma~\ref{lemma:Zn}(i).
	Recall that, for every order-preserving epimorphism
	$\eta\colon\Theta\to\mathbb Z_m$, the orders of the
	images of the canonical generators are prescribed
	by the periods of $\sigma$.
	In particular, if a cycle $(i_1,\ldots,i_k)$ of
	$\alpha$ is contained in the block of
	$\mathcal{P}_{\sigma}$ corresponding to the period
	$m_t$, then $|\bar{x}_{i_j}|=m_t$ for every
	$j=1,\ldots,k$.
	Assertion (ii) now follows from
	Lemma~\ref{lemma:Zn}(iv).
\end{proof}

\begin{lemma}\label{lem:u=1}
	Let $\alpha \in \symg{\mathcal{P}_{\sigma}, r}$
	and let
	$\eta = (\bar{x}_1,\bar{x}_2,\dots,\bar{x}_r)
	\in \mathrm{Fix}(1,\alpha)$.
	Then for every cycle $(i_1,\dots,i_k)$ of $\alpha$,
	we have
	\[
	\bar{x}_{i_1}=\bar{x}_{i_2}=\cdots
	=\bar{x}_{i_k}=\bar{y}
	\]
	for some non-zero $\bar{y}\in\mathbb Z_m$.
	In particular, $\eta$ is constant on each orbit
	of $\alpha$.
\end{lemma}

\begin{proof}
	Since $\eta\in\mathrm{Fix}(1,\alpha)$, we have
	$\eta=\eta\cdot\alpha$. Equivalently,
	$\bar{x}_i=\bar{x}_{\alpha(i)}$ for all
	$1\leq i\leq r$.
	Hence, for every cycle $(i_1,\dots,i_k)$ of $\alpha$,
	we obtain
	\[
	\bar{x}_{i_1}=\bar{x}_{i_2}=\cdots
	=\bar{x}_{i_k}.
	\]
	Since the orders of the images of the canonical
	generators of $\Theta$ are prescribed by the periods
	of $\sigma$, all these images are non-zero.
	Thus, setting $\bar{y}=\bar{x}_{i_1}$ completes
	the proof.
\end{proof}

Let $\alpha\in\symg{\mathcal{P}_\sigma,r}$ and let
$\mathcal{C}(\alpha)$ denote the set of all disjoint
cycles of $\alpha$, including cycles of length one.
For each $C\in\mathcal{C}(\alpha)$, let $|C|$ denote
its length and $m_C$ the period corresponding to
the block of $\mathcal{P}_\sigma$ containing $C$.

\begin{lemma}\label{lem:iff}
	Let $u\in\mathbb{Z}_m^*$ and
	$\alpha\in\symg{\mathcal{P}_\sigma,r}$.
	Then $\mathrm{Fix}(u^{-1},\alpha)$ is non-empty
	if and only if the following conditions hold:
	\begin{enumerate}[(i)]
		\item $m_C\mid(u^{|C|}-1)$ for every
		$C\in\mathcal{C}(\alpha)$;
		
		\item there exist elements
		$y_C\in\mathbb{Z}_m$ of additive order $m_C$,
		one for each $C\in\mathcal{C}(\alpha)$,
		such that
		\[
		\sum_{C\in\mathcal{C}(\alpha)}
		(1+u+\cdots+u^{|C|-1})y_C
		\equiv 0\pmod m.
		\]
	\end{enumerate}
\end{lemma}
\begin{proof}
	Let $\eta\in\mathrm{Fix}(u^{-1},\alpha)$,
	where $\eta=(\bar{x}_1,\dots,\bar{x}_r)$.
	By Lemma~\ref{lem:u=1} and
	Lemma~\ref{lemma:Zn}(iii), for every cycle
	$C=(i_1,\dots,i_s)\in\mathcal{C}(\alpha)$,
	there exists an element $y_C\in\mathbb{Z}_m$
	of additive order $m_C$ such that
	\begin{equation}\label{eq:xik}
	\bar{x}_{i_k}=u^{k-1}y_C,
	\qquad k=1,\ldots,s,
	\end{equation}
	and $(u^s-1)y_C=0$.
	Since $|y_C|=m_C$ and $s=|C|$, we obtain
	$m_C\mid(u^{|C|}-1)$, proving condition (i).
	
	Since the sum of all the entries of $\eta$
	is zero, we obtain
	\[
	0=\sum_{i=1}^r\bar{x}_i
	=\sum_{C\in\mathcal{C}(\alpha)}
	(1+u+\cdots+u^{|C|-1})y_C.
	\]
	Hence condition (ii) holds.
	
	Conversely, assume that conditions (i) and (ii)
	hold. Choose elements $y_C$ satisfying
	condition (ii). For each cycle
	$C=(i_1,\dots,i_s)\in\mathcal{C}(\alpha)$,
	define
	\[
	\bar{x}_{i_k}=u^{k-1}y_C,
	\qquad k=1,\ldots,s.
	\]
	
	Since $u\in\mathbb{Z}_m^*$, each of these
	elements has additive order $m_C$.
	By condition (ii), the sum of all the
	entries is zero.
	Thus the assignment $x_i\mapsto\bar{x}_i$
	defines an order-preserving homomorphism
	$\eta\colon\Theta\to\mathbb{Z}_m$.
	Since $m=\lcm(m_1,\ldots,m_\ell)$,
	the homomorphism $\eta$ is surjective.
	
	By construction,
	\[
	u\bar{x}_{i_k}=\bar{x}_{i_{k+1}},
	\qquad k=1,\ldots,s-1,
	\]
	and condition (i) ensures that
	\[
	u\bar{x}_{i_s}=u^s y_C
	=y_C=\bar{x}_{i_1}.
	\]
	Since $C$ was chosen arbitrarily, we obtain
	$u\bar{x}_i=\bar{x}_{i\alpha}$
	for every $1\leq i\leq r$.
	Therefore, $u\cdot\eta=\eta\cdot\alpha$,
	and hence $\eta\in\mathrm{Fix}(u^{-1},\alpha)$.
\end{proof}
To determine the cardinality of
$\mathrm{Fix}(u^{-1},\alpha)$, we now arrange
the cycles of $\alpha$ according to their lengths
and the blocks of $\mathcal{P}_\sigma$ to which
they belong. For the cycles of length $s$ contained in
$\mathcal{P}_\sigma(j)$, we fix a linear order.
Denote by $\alpha_{j,s,t}$ the $t$-th cycle of length
$s$ in the block $\mathcal{P}_\sigma(j)$.
Then we can write
\[
\alpha =
\prod_{j=1}^{\ell}
\prod_{s=1}^{q_j}
\prod_{t=1}^{c_{s,j}} \alpha_{j,s,t}.
\]
For $C=\alpha_{j,s,t}$, we have
$|C|=s$ and $m_C=m_j$.
Setting $y_{j,s,t}=y_C$, the congruence in
Lemma~\ref{lem:iff}(ii) takes the form
\begin{equation}\label{eq:cycle-congruence}
	\sum_{j=1}^{\ell}
	\sum_{s=1}^{q_j}
	\sum_{t=1}^{c_{s,j}}
	(1+u+\cdots+u^{s-1})y_{j,s,t}
	\equiv 0\pmod m.
\end{equation}

Since each $y_{j,s,t}$ has additive order $m_j$,
it can be uniquely expressed as
\[
y_{j,s,t}=\frac{m}{m_j}z_{j,s,t},
\qquad z_{j,s,t}\in\mathbb{Z}_{m_j}^*.
\]
For $u\in\mathbb{Z}_m^*$,
$1\leq j\leq\ell$ and $1\leq s\leq q_j$,
we define
\begin{equation}\label{eq:cycle-coefficient}
	a_{u,j,s}=
	(1+u+\cdots+u^{s-1})\frac{m}{m_j}.
\end{equation}
Here $u$ is identified with its least non-negative
integer representative modulo $m$.
Consequently, the congruence in
Lemma~\ref{lem:iff}(ii) can be rewritten as
\begin{equation}\label{eq:aujs}
\sum_{j=1}^{\ell}
\sum_{s=1}^{q_j}
\sum_{t=1}^{c_{s,j}}
a_{u,j,s}z_{j,s,t}
\equiv 0\pmod m.
\end{equation}
Recall that $\Phi$ denotes the von Sterneck function
(see Equation~\eqref{Vonsterneck}). In the products below, factors with exponent
$c_{s,j}=0$ are understood to be equal to $1$.

\begin{proposition}\label{prop:mainformula}
	Let $u\in\mathbb{Z}_m^*$ and
	$\alpha\in\symg{\mathcal{P}_\sigma,r}$.
	If $m_j\mid(u^s-1)$ whenever $c_{s,j}>0$,
	then
	\[
	|\mathrm{Fix}(u^{-1},\alpha)|
	=
	\frac{1}{m}
	\left(
	\prod_{j=1}^{\ell}
	\phi(m_j)^{\cyc{j,\alpha}}
	\right)
	\left(
	\sum_{d\mid m}
	\phi(d)^{1-\cyc{\alpha}}
	\prod_{j=1}^{\ell}
	\prod_{s=1}^{q_j}
	\Phi(a_{u,j,s},d)^{c_{s,j}}
	\right).
	\]
\end{proposition}

\begin{proof}
	By assumption, condition (i) of Lemma~\ref{lem:iff}
	is satisfied.
	Fixing a leading index $i_0$ in each cycle $\alpha_{j,s,t}$ of $\alpha$,
	the definition of epimorphisms by using Equation~\eqref{eq:xik} in the proof of Lemma~\ref{lem:iff}
	establishes a bijection between the elements of
	$\mathrm{Fix}(u^{-1},\alpha)$ and the solutions
	of Equation~\eqref{eq:aujs}. 
	Note that this bijection holds even if both sets
	are empty.
	
	Observe that linear conguence~\eqref{eq:aujs} satisfies the conditions of Theorem~\ref{prop:Hungarians} with variables $z_{j,s,t}$, coefficients $b=0$ and $a_{u,j,s}$, not depending on $t$. Each positive divisor $w_{j,s,t}$ (denoted $w_i$ in Theorem~\ref{prop:Hungarians}) associated to the variable $z_{j,s,t}$ satisifies $w_{j,s,t} = \gcd(z_{j,s,t}, m) = 1$.
	Applying Theorem~\ref{prop:Hungarians},
	and subsequently using the definition of
	$a_{u,j,s}$ in Equation~\eqref{eq:cycle-coefficient}
	and the von Sterneck function
	in Equation~\eqref{Vonsterneck}, we obtain
	\begin{align*}
		|\mathrm{Fix}(u^{-1},\alpha)|
		&=
		\frac{1}{m}
		\left(
		\prod_{j,s,t}
		\phi\left(\frac{m}{\frac{m}{m_j}}\right)
		\right)
		\left(
		\sum_{d\mid m}\phi(d)
		\prod_{j,s,t}
		\frac{
			\mu\left(
			\frac{d}{
				\gcd((1+u+\cdots+u^{s-1})
				\frac{m}{m_j},d)
			}
			\right)
		}{
			\phi\left(
			\frac{d}{
				\gcd((1+u+\cdots+u^{s-1})
				\frac{m}{m_j},d)
			}
			\right)
		}
		\right)\\
		&=
		\frac{1}{m}
		\left(
		\prod_{j=1}^{\ell}
		\prod_{s=1}^{q_j}
		\prod_{t=1}^{c_{s,j}}\phi(m_j)
		\right)
		\left(
		\sum_{d\mid m}\phi(d)
		\left(
		\prod_{j=1}^{\ell}
		\prod_{s=1}^{q_j}
		\prod_{t=1}^{c_{s,j}}
		\frac{\Phi(a_{u,j,s},d)}{\phi(d)}
		\right)
		\right)\\
		&=
		\frac{1}{m}
		\left(
		\prod_{j=1}^{\ell}
		\prod_{s=1}^{q_j}
		\phi(m_j)^{c_{s,j}}
		\right)
		\left(
		\sum_{d\mid m}\phi(d)
		\left(
		\prod_{j=1}^{\ell}
		\prod_{s=1}^{q_j}
		\left(
		\frac{\Phi(a_{u,j,s},d)}{\phi(d)}
		\right)^{c_{s,j}}
		\right)
		\right)\\
		&=
		\frac{1}{m}
		\left(
		\prod_{j=1}^{\ell}
		\phi(m_j)^{\sum_{s=1}^{q_j}c_{s,j}}
		\right)
		\left(
		\sum_{d\mid m}\phi(d)
		\left(
		\prod_{j=1}^{\ell}
		\prod_{s=1}^{q_j}
		\frac{
			\Phi(a_{u,j,s},d)^{c_{s,j}}
		}{
			\phi(d)^{c_{s,j}}
		}
		\right)
		\right).
	\end{align*}
	
	Finally, using the identities for $\cyc{j,\alpha}$
	and $\cyc{\alpha}$ in Equation~\eqref{eq:cycle-counts},
	we obtain
\begin{equation}\label{eq:mainformula}
	\begin{aligned}
		|\mathrm{Fix}(u^{-1},\alpha)|
		&=
		\frac{1}{m}
		\biggl(
		\prod_{j=1}^{\ell}
		\phi(m_j)^{\cyc{j,\alpha}}
		\biggr)
		\biggl(
		\sum_{d\mid m}
		{\phi(d)^{\bigg( 1-\sum_{s,j}c_{s,j}\bigg)}}
		\prod_{j=1}^{\ell}
		\prod_{s=1}^{q_j}
		\Phi(a_{u,j,s},d)^{c_{s,j}}
		\biggr)\\
		&=
		\frac{1}{m}
		\biggl(
		\prod_{j=1}^{\ell}
		\phi(m_j)^{\cyc{j,\alpha}}
		\biggr)
		\biggl(
		\sum_{d\mid m}
		\phi(d)^{1-\cyc{\alpha}}
		\prod_{j=1}^{\ell}
		\prod_{s=1}^{q_j}
		\Phi(a_{u,j,s},d)^{c_{s,j}}
		\biggr).\qedhere
	\end{aligned}
\end{equation}
\end{proof}

To apply Burnside's lemma together with
Proposition~\ref{prop:mainformula}, we first identify
the units $u\in\mathbb{Z}_m^*$ for which
$\mathrm{Fix}(u^{-1},\alpha)$ may be non-empty.
Motivated by condition (i) of Lemma~\ref{lem:iff},
for a given $\alpha\in\symg{\mathcal{P}_\sigma,r}$
we define
\[
\mathcal{U}_{\alpha}^m(j)
=
\{u\in\mathbb{Z}_m^* :
m_j\mid u^s-1
\text{ for all $s$ such that } c_{s,j}>0\},
\]
and let
\[
\mathcal{U}_{\alpha}^m
=
\bigcap_{j=1}^{\ell}\mathcal{U}_{\alpha}^m(j).
\]
By Lemma~\ref{lem:iff},
$\mathrm{Fix}(u^{-1},\alpha)=\emptyset$
whenever $u\notin\mathcal{U}_{\alpha}^m$.

Since these sets depend only on the numbers
$c_{s,j}$, we may define them directly for any
refinement $\mathcal P\preceq\mathcal P_\sigma$.
Namely, we set
\[
\mathcal{U}_{\mathcal{P}}^m(j)
=
\{u\in\mathbb{Z}_m^* :
m_j\mid u^s-1
\text{ for all $s$ such that } c_{s,j}>0\},
\]
and let
\[
\mathcal{U}_{\mathcal{P}}^m
=
\bigcap_{j=1}^{\ell}
\mathcal{U}_{\mathcal{P}}^m(j).
\]
We observe that each $\mathcal{U}_{\mathcal{P}}^m(j)$
is a subgroup of $\mathbb{Z}_m^*$, and hence
so is $\mathcal{U}_{\mathcal{P}}^m$. In particular, if $\mathcal P=\mathcal P_\alpha$,
then $\mathcal U_{\mathcal P}^m(j)=\mathcal U_\alpha^m(j)$
for every $j=1,\ldots,\ell$, and
$\mathcal U_{\mathcal P}^m=\mathcal U_\alpha^m$.

We are now ready to prove the general enumeration
theorem for the reduced algebraic problem.

\begin{theorem}[General Enumeration Formula]\label{thm:mainformula}
	Let $\Theta$ be the abstract group with planar signature
	$\sigma=(0;m_1^{q_1},\ldots,m_\ell^{q_\ell})$,
	where $m_1<\cdots<m_\ell$,
	$r=\sum_{j=1}^{\ell}q_j\geq 1$, and
	$m=\lcm(m_1,\ldots,m_\ell)$.
	Then the number of orbits of $\Epi{\Theta,\mathbb{Z}_m}$
	under the action of
	$\mathbb{Z}_m^*\times\symg{\mathcal{P}_\sigma,r}$
	is given by
	\[
	\left|
	\frac{\Epi{\Theta,\mathbb{Z}_m}}
	{\mathbb{Z}_m^*\times\symg{\mathcal{P}_\sigma,r}}
	\right|
	=
	\frac{1}{m\phi(m)}
	\sum_{\mathcal{P}\preceq\mathcal{P}_\sigma}
	\left(
	\prod_{j=1}^{\ell}
	\frac{\phi(m_j)^{\cyc{j,\mathcal{P}}}}
	{\prod_{s=1}^{q_j}s^{c_{s,j}}\,c_{s,j}!}
	\right)
	\sum_{u\in\mathcal{U}_{\mathcal{P}}^m}
	\mathcal{F}_m(u,\mathcal{P}),
	\]
	where
	\begin{equation}\label{eq:Fm}
	\mathcal{F}_m(u,\mathcal{P})
	=
	\sum_{d\mid m}
	\phi(d)^{1-\cyc{\mathcal{P}}}
	\left(
	\prod_{j=1}^{\ell}
	\prod_{s=1}^{q_j}
	\Phi(a_{u,j,s},d)^{c_{s,j}}
	\right).
	\end{equation}
\end{theorem}

\begin{proof}
	By the orbit counting lemma, see
	Equation~\eqref{eq:burnside-enumeration},
	we have
	\begin{align*}
		\left|
		\frac{\Epi{\Theta,\mathbb{Z}_m}}
		{\mathbb{Z}_m^*\times\symg{\mathcal{P}_\sigma,r}}
		\right|
		&=
		\frac{1}{\phi(m)\prod_{j=1}^{\ell}q_j!}
		\sum_{\alpha\in\symg{\mathcal{P}_\sigma,r}}
		\sum_{u\in\mathbb{Z}_m^*}
		|\mathrm{Fix}(u,\alpha)|\\
		&=
		\frac{1}{\phi(m)\prod_{j=1}^{\ell}q_j!}
		\sum_{\alpha\in\symg{\mathcal{P}_\sigma,r}}
		\sum_{u\in\mathbb{Z}_m^*}
		|\mathrm{Fix}(u^{-1},\alpha)|,
	\end{align*}
	where the second equality follows from the fact
	that inversion is a bijection on $\mathbb{Z}_m^*$.
	
	By Lemma~\ref{lem:iff},
	$\mathrm{Fix}(u^{-1},\alpha)=\emptyset$
	whenever $u\notin\mathcal{U}_\alpha^m$.
	Consequently, the inner summation can be restricted
	to the units in $\mathcal{U}_\alpha^m$, yielding
	\begin{equation}\label{eq:1}
		\left|
		\frac{\Epi{\Theta,\mathbb{Z}_m}}
		{\mathbb{Z}_m^*\times\symg{\mathcal{P}_\sigma,r}}
		\right|
		=
		\frac{1}{\phi(m)\prod_{j=1}^{\ell}q_j!}
		\sum_{\alpha\in\symg{\mathcal{P}_\sigma,r}}
		\sum_{u\in\mathcal{U}_\alpha^m}
		|\mathrm{Fix}(u^{-1},\alpha)|.
	\end{equation}
	
	For every $u\in\mathcal{U}_\alpha^m$,
	the assumptions of Proposition~\ref{prop:mainformula}
	are satisfied. Applying this proposition, we obtain
	\begin{align}\label{eq:2}
		&\sum_{\alpha\in\symg{\mathcal{P}_\sigma,r}}
		\sum_{u\in\mathcal{U}_\alpha^m}
		|\mathrm{Fix}(u^{-1},\alpha)|\\
		&\quad=
		\sum_{\alpha\in\symg{\mathcal{P}_\sigma,r}}
		\sum_{u\in\mathcal{U}_\alpha^m}
		\Biggl[
		\frac{1}{m}
		\left(
		\prod_{j=1}^{\ell}
		\phi(m_j)^{\cyc{j,\alpha}}
		\right)\nonumber\times
		\sum_{d\mid m}
		\phi(d)^{1-\cyc{\alpha}}
		\left(
		\prod_{j=1}^{\ell}
		\prod_{s=1}^{q_j}
		\Phi(a_{u,j,s},d)^{c_{s,j}}
		\right)
		\Biggr].
	\end{align}
	
	For a given $j$, the number of permutations of
	$\mathcal{P}_\sigma(j)$ with prescribed cycle
	structure $\{s^{c_{s,j}}\}_{s=1}^{q_j}$ is
	\[
	\frac{q_j!}
	{\prod_{s=1}^{q_j}s^{c_{s,j}}c_{s,j}!}.
	\]
	Since the permutations on distinct blocks of
	$\mathcal{P}_\sigma$ can be chosen independently,
	the number of permutations
	$\alpha\in\symg{\mathcal{P}_\sigma,r}$
	for which $\mathcal{P}_\alpha$ is of a prescribed
	type $\mathcal{P}\preceq\mathcal{P}_\sigma$ is
	\begin{equation}\label{eq:permutation-count}
		N(\mathcal{P})
		=
		\prod_{j=1}^{\ell}
		\frac{q_j!}
		{\prod_{s=1}^{q_j}s^{c_{s,j}}c_{s,j}!}.
	\end{equation}
	
	Observe that the summand in Equation~\eqref{eq:2}
	and the set $\mathcal{U}_\alpha^m$ depend on
	$\alpha$ only through the multiplicities $c_{s,j}$,
	and hence only on the type of $\mathcal{P}_\alpha$.
	We can therefore group the permutations according
	to these types and replace the summation over
	$\alpha$ by a summation over the types of refinements
	$\mathcal{P}\preceq\mathcal{P}_\sigma$, as described
	in Equation~\eqref{eq:refinement-types}.
	Each type contributes with multiplicity
	$N(\mathcal{P})$, and
	$\mathcal{U}_\alpha^m=\mathcal{U}_\mathcal{P}^m$
	for every $\alpha$ of the corresponding type.
	Thus, we obtain
	\begin{align*}
		&\sum_{\alpha\in\symg{\mathcal{P}_\sigma,r}}
		\sum_{u\in\mathcal{U}_\alpha^m}
		|\mathrm{Fix}(u^{-1},\alpha)|\\
		&\quad=
		\sum_{\mathcal{P}\preceq\mathcal{P}_\sigma}
		\sum_{u\in\mathcal{U}_\mathcal{P}^m}
		\left(
		\prod_{j=1}^{\ell}
		\frac{q_j!}
		{\prod_{s=1}^{q_j}s^{c_{s,j}}c_{s,j}!}
		\right)
		\Biggl[
		\frac{1}{m}
		\left(
		\prod_{j=1}^{\ell}
		\phi(m_j)^{\cyc{j,\mathcal{P}}}
		\right)\times
		\sum_{d\mid m}
		\phi(d)^{1-\cyc{\mathcal{P}}}
		\left(
		\prod_{j=1}^{\ell}
		\prod_{s=1}^{q_j}
		\Phi(a_{u,j,s},d)^{c_{s,j}}
		\right)
		\Biggr]\\
		&\quad=
		\frac{\prod_{j=1}^{\ell}q_j!}{m}
		\sum_{\mathcal{P}\preceq\mathcal{P}_\sigma}
		\sum_{u\in\mathcal{U}_\mathcal{P}^m}
		\Biggl[
		\left(
		\prod_{j=1}^{\ell}
		\frac{\phi(m_j)^{\cyc{j,\mathcal{P}}}}
		{\prod_{s=1}^{q_j}s^{c_{s,j}}c_{s,j}!}
		\right)\times
		\sum_{d\mid m}
		\phi(d)^{1-\cyc{\mathcal{P}}}
		\left(
		\prod_{j=1}^{\ell}
		\prod_{s=1}^{q_j}
		\Phi(a_{u,j,s},d)^{c_{s,j}}
		\right)
		\Biggr].
	\end{align*}
	
	Using the definition of $\mathcal{F}_m(u,\mathcal{P})$
	and substituting the resulting expression into
	Equation~\eqref{eq:1}, we obtain
	\[
	\left|
	\frac{\Epi{\Theta,\mathbb{Z}_m}}
	{\mathbb{Z}_m^*\times\symg{\mathcal{P}_\sigma,r}}
	\right|
	=
	\frac{1}{m\phi(m)}
	\sum_{\mathcal{P}\preceq\mathcal{P}_\sigma}
	\left(
	\prod_{j=1}^{\ell}
	\frac{\phi(m_j)^{\cyc{j,\mathcal{P}}}}
	{\prod_{s=1}^{q_j}s^{c_{s,j}}c_{s,j}!}
	\right)
	\sum_{u\in\mathcal{U}_\mathcal{P}^m}
	\mathcal{F}_m(u,\mathcal{P}).
	\qedhere
	\]
\end{proof}

We are now in a position to solve the original geometric
enumeration problem. Combining the reduction established
in Section~3 with Theorem~\ref{thm:mainformula},
we obtain the following result.

\begin{theorem}[Enumeration of Cyclic Actions]
	\label{thm:cyclic-actions-enumeration}
	Let $n\geq 2$ and let
	$\sigma=(\gamma;m_1^{q_1},\ldots,m_\ell^{q_\ell})$
	be a hyperbolic signature, where
	$m_1<\cdots<m_\ell$ and
	$r=\sum_{j=1}^{\ell}q_j\geq 1$.
	Put $m=\lcm(m_1,\ldots,m_\ell)$ and suppose
	that $m\mid n$, with equality if $\gamma=0$. 
	Let $\mathcal P_\sigma$ be the partition of
	$\{1,\ldots,r\}$ determined by equality of the periods
	of $\sigma$.
Then the number of topological equivalence classes
of faithful orientation-preserving actions of the cyclic
group $\mathbb{Z}_n$ on compact Riemann surfaces such
that the quotient orbifold has signature $\sigma$
is given by

	\[
	\frac{1}{m\phi(m)}
	\sum_{\mathcal{P}\preceq\mathcal{P}_\sigma}
	\left(
	\prod_{j=1}^{\ell}
	\frac{\phi(m_j)^{\cyc{j,\mathcal{P}}}}
	{\prod_{s=1}^{q_j}s^{c_{s,j}}\,c_{s,j}!}
	\right)
	\sum_{u\in\mathcal{U}_{\mathcal{P}}^m}
	\mathcal{F}_m(u,\mathcal{P}),
	\]
	where $\mathcal{F}_m(u,\mathcal{P})$ is defined
	in Theorem~\ref{thm:mainformula}.
\end{theorem}

\begin{proof}
	Let $\Gamma$ be a Fuchsian group with signature
	$\sigma$ and let $\Theta$ be the abstract group
	with planar signature
	$(0;m_1^{q_1},\ldots,m_\ell^{q_\ell})$.
	By the correspondence between cyclic actions
	and order-preserving epimorphisms, the number
	of topological equivalence classes in question
	is equal to
	\[
	\left|
	\frac{\Epi{\Gamma,\mathbb{Z}_n}}
	{\mathbb{Z}_n^*\times\autp{\Gamma}}
	\right|.
	\]
	If $\gamma\geq 1$, Theorem~\ref{thm:correspond}
	yields
	\[
	\left|
	\frac{\Epi{\Gamma,\mathbb{Z}_n}}
	{\mathbb{Z}_n^*\times\autp{\Gamma}}
	\right|
	=
	\left|
	\frac{\Epi{\Theta,\mathbb{Z}_m}}
	{\mathbb{Z}_m^*\times\symg{\mathcal{P}_\sigma,r}}
	\right|.
	\]
	If $\gamma=0$, then $n=m$, and the same equality
	follows directly from Theorem~\ref{thm:sym(P,r)}.
	
	The statement now follows from
	Theorem~\ref{thm:mainformula}.
\end{proof}

The formula in Theorem~\ref{thm:cyclic-actions-enumeration}
depends only on the periods and their multiplicities.
In particular, subject to the assumptions of the theorem,
the number of topological equivalence classes is
independent of both the genus $\gamma$ of the quotient
orbifold and the order $n$ of the acting cyclic group.

For completeness, we also consider the enumeration
of orbits of $\Epi{\Theta,\mathbb{Z}_m}$ under the action
of the permutation group $\symg{\mathcal{P}_\sigma,r}$
alone. For $\alpha\in\symg{\mathcal{P}_\sigma,r}$, we write
\[
\mathrm{Fix}(\alpha)
=
\{\eta\in\Epi{\Theta,\mathbb{Z}_m}:
\eta\cdot\alpha=\eta\}.
\]
Since $\mathrm{Fix}(\alpha)=\mathrm{Fix}(1,\alpha)$,
Proposition~\ref{prop:mainformula} immediately yields
the following corollary. 

\begin{corollary}\label{cor:Fix(alpha-3)}
	Let $\alpha\in\symg{\mathcal{P}_\sigma,r}$ acts on $\Epi{\Theta,\mathbb{Z}_m}$. Then 
	
\[
|\mathrm{Fix}(\alpha)|
=
\frac{1}{m}
\left(
\prod_{j=1}^{\ell}
\phi(m_j)^{\cyc{j,\alpha}}
\right)
\left(
\sum_{d\mid m}
\phi(d)^{1-\cyc{\alpha}}
\prod_{j=1}^{\ell}
\prod_{s=1}^{q_j}
\Phi\left(\frac{sm}{m_j},d\right)^{c_{s,j}}
\right).
\]
\end{corollary}

\begin{proof}
	For $u=1$, the divisibility condition in
	Proposition~\ref{prop:mainformula} is automatically
	satisfied. Moreover, by
	Equation~\eqref{eq:cycle-coefficient}, we have
	$a_{1,j,s}=sm/m_j$.
	Substituting $u=1$ into the formula in
	Proposition~\ref{prop:mainformula} yields the statement.
\end{proof}

Combining Corollary~\ref{cor:Fix(alpha-3)} with the orbit counting lemma
and grouping permutations according to their cycle
structures, as in the proof of
Theorem~\ref{thm:mainformula}, we obtain the following
enumeration result.

\begin{corollary}\label{cor:permutation-enumeration}
	Let $\Theta$ be the abstract group with planar signature
	$\sigma=(0;m_1^{q_1},\ldots,m_\ell^{q_\ell})$,
	where $m_1<\cdots<m_\ell$,
	$r=\sum_{j=1}^{\ell}q_j\geq 1$, and
	$m=\lcm(m_1,\ldots,m_\ell)$.
	Then the number of orbits of $\Epi{\Theta,\mathbb{Z}_m}$
	under the action of $\symg{\mathcal{P}_\sigma,r}$
	is given by
	\[
	\left|
	\frac{\Epi{\Theta,\mathbb{Z}_m}}
	{\symg{\mathcal{P}_\sigma,r}}
	\right|
	=
	\frac{1}{m}
	\sum_{\mathcal{P}\preceq\mathcal{P}_\sigma}
	\left(
	\prod_{j=1}^{\ell}
	\frac{\phi(m_j)^{\cyc{j,\mathcal{P}}}}
	{\prod_{s=1}^{q_j}s^{c_{s,j}}\,c_{s,j}!}
	\right)
	\mathcal{F}_m(1,\mathcal{P}),
	\]
	where
	\[
	\mathcal{F}_m(1,\mathcal{P})
	=
	\sum_{d\mid m}
	\phi(d)^{1-\cyc{\mathcal{P}}}
	\left(
	\prod_{j=1}^{\ell}
	\prod_{s=1}^{q_j}
	\Phi\left(\frac{sm}{m_j},d\right)^{c_{s,j}}
	\right).
	\]
\end{corollary}

\begin{proof}
	By the orbit counting lemma, we have
	\[
	\left|
	\frac{\Epi{\Theta,\mathbb{Z}_m}}
	{\symg{\mathcal{P}_\sigma,r}}
	\right|
	=
	\frac{1}{\prod_{j=1}^{\ell}q_j!}
	\sum_{\alpha\in\symg{\mathcal{P}_\sigma,r}}
	|\mathrm{Fix}(\alpha)|.
	\]
	By Corollary~\ref{cor:Fix(alpha-3)}, the cardinality
	of $\mathrm{Fix}(\alpha)$ depends only on the type
	of the partition $\mathcal{P}_\alpha$.
	Grouping permutations according to these types,
	as in the proof of Theorem~\ref{thm:mainformula},
	we obtain
	\[
	\left|
	\frac{\Epi{\Theta,\mathbb{Z}_m}}
	{\symg{\mathcal{P}_\sigma,r}}
	\right|
	=
	\frac{1}{m\prod_{j=1}^{\ell}q_j!}
	\sum_{\mathcal{P}\preceq\mathcal{P}_\sigma}
	N(\mathcal{P})
	\left(
	\prod_{j=1}^{\ell}
	\phi(m_j)^{\cyc{j,\mathcal{P}}}
	\right)
	\mathcal{F}_m(1,\mathcal{P}).
	\]
	Substituting the expression for $N(\mathcal{P})$
	given in Equation~\eqref{eq:permutation-count}
	yields the statement.
\end{proof}

\section{Arithmetic Properties of the Enumeration Formula}
\label{sec:arithmetic}

\noindent{}In this section, we investigate some arithmetic
properties of the enumeration formula established in
Theorem~\ref{thm:mainformula}. Recall that if a cyclic
group of order $n$ acts on a Riemann surface with signature
$\sigma=(\gamma;m_1,\ldots,m_r)$, then
$m=\lcm(m_1,\ldots,m_r)$ divides $n$, with equality
whenever $\gamma=0$. We show that the prime power
decomposition of $m$ gives rise to a corresponding
multiplicative decomposition of the inner sum in the
enumeration formula.
We pay particular attention to the case where $m$ is
a prime $p$. In this case, all the periods are necessarily
equal to $p$, and we obtain an explicit enumeration
formula closely related to circular binomial coefficients.
This observation led us to consider whether similar
results could be obtained by relaxing the assumption
that $m$ is prime while retaining the uniformity of
the signature, thus allowing all the periods to be
equal to an arbitrarily chosen power of $p$.

\subsection{Multiplicative decomposition and reduction to prime powers}
\label{subsec:decomposition}

We begin with the case of pairwise distinct periods.

\begin{corollary}\label{cor:distinct-periods}
	Let $\Theta$ be the abstract group with planar signature
	$\sigma=(0;m_1,\ldots,m_r)$, where
	$m_1,\ldots,m_r$ are pairwise distinct and $r\geq 1$.
	Let $m=\lcm(m_1,\ldots,m_r)$.
	Then the number of orbits of $\Epi{\Theta,\mathbb{Z}_m}$
	under the action of
	$\mathbb{Z}_m^*\times\symg{\mathcal{P}_\sigma,r}$
	is given by
	\[
	\left|
	\frac{\Epi{\Theta,\mathbb{Z}_m}}
	{\mathbb{Z}_m^*\times\symg{\mathcal{P}_\sigma,r}}
	\right|
	=
	\frac{\prod_{j=1}^{r}\phi(m_j)}{m\phi(m)}
	\sum_{d\mid m}
	\frac{\prod_{j=1}^{r}\Phi(m/m_j,d)}
	{\phi(d)^{r-1}}.
	\]
\end{corollary}

\begin{proof}
	Since $m_1,\ldots,m_r$ are pairwise distinct,
	we have $\ell=r$ and $q_j=1$ for every
	$1\leq j\leq r$.
	Thus, $\mathcal{P}_\sigma$ consists of $r$ singleton
	blocks, and its only refinement is
	$\mathcal{P}=\mathcal{P}_\sigma$.
	Consequently, $c_{1,j}=1$,
	$\cyc{j,\mathcal{P}}=1$ for every $1\leq j\leq r$,
	and $\cyc{\mathcal{P}}=r$. Moreover, $u\in\mathcal{U}_{\mathcal{P}}^m$
	if and only if $u\equiv 1\pmod{m_j}$
	for every $j$.
	Since $m=\lcm(m_1,\ldots,m_r)$, it follows that
	$\mathcal{U}_{\mathcal{P}}^m=\{1\}$. Finally, by Equation~\eqref{eq:cycle-coefficient},
	we have $a_{1,j,1}=m/m_j$.
	Substituting these values into the formula in
	Theorem~\ref{thm:mainformula} yields the statement.
\end{proof}

For certain admissible units, the function $\mathcal F_m(u,\mathcal P)$ takes a particularly simple value.

\begin{lemma}\label{lem:mu(u-1)=0}
	Let $\sigma=(0;m_1^{q_1},\ldots,m_\ell^{q_\ell})$, let $m=\lcm(m_1,\ldots,m_\ell)$, and let $\mathcal P\preceq\mathcal P_\sigma$. If $u\in\mathcal U_{\mathcal P}^m$ and $u-1\in\mathbb Z_m^*$, then $\mathcal F_m(u,\mathcal P)=m$.
\end{lemma}
\begin{proof}
	For every $j,s$ with $c_{s,j}>0$, admissibility gives $m_j\mid(u^s-1)$. Since $\gcd(u-1,m_j)=1$, the identity
	\[
	u^s-1=(u-1)(1+u+\cdots+u^{s-1})
	\]
	implies that $m_j\mid(1+u+\cdots+u^{s-1})$. Hence $m\mid a_{u,j,s}$ and, for every $d\mid m$, we have $\Phi(a_{u,j,s},d)=\phi(d)$. Substituting into the definition of $\mathcal F_m$, see equation~\eqref{eq:Fm}, we obtain
	\[
	\mathcal F_m(u,\mathcal P)=\sum_{d\mid m}\phi(d)=m.\qedhere
	\]
\end{proof}

We next show that the inner sum in the enumeration formula can be decomposed according to the prime power decomposition of $m$. In the following theorem, the original blocks and the numbers $c_{s,j}$ are kept fixed when the periods are reduced, even if some reduced periods coincide or become equal to $1$.

\begin{theorem}[Multiplicative Decomposition]\label{prop:sum-F-multiplicative}
	Let $\sigma=(0;m_1^{q_1},\ldots,m_\ell^{q_\ell})$, let $m=\lcm(m_1,\ldots,m_\ell)$, and let $\mathcal P\preceq\mathcal P_\sigma$ be fixed. Suppose that $m=kl$, where $k,l>1$ and $\gcd(k,l)=1$. For each $j$, put $k_j=\gcd(m_j,k)$ and $l_j=\gcd(m_j,l)$, so that $m_j=k_jl_j$. Define $\mathcal U_{\mathcal P}^k$ and $\mathcal F_k$ using the periods $k_j$ in place of $m_j$, and define $\mathcal U_{\mathcal P}^l$ and $\mathcal F_l$ analogously. Then
	\[
	\sum_{u\in\mathcal U_{\mathcal P}^{m}}\mathcal F_m(u,\mathcal P)
	=
	\left(\sum_{u_k\in\mathcal U_{\mathcal P}^{k}}\mathcal F_k(u_k,\mathcal P)\right)
	\left(\sum_{u_l\in\mathcal U_{\mathcal P}^{l}}\mathcal F_l(u_l,\mathcal P)\right).
	\]
\end{theorem}
\begin{proof}
	By the Chinese remainder theorem, reduction modulo $k$ and $l$ gives a bijection between $\mathcal U_{\mathcal P}^{m}$ and $\mathcal U_{\mathcal P}^{k}\times\mathcal U_{\mathcal P}^{l}$, since $m_j\mid(u^s-1)$ if and only if $k_j\mid(u_k^s-1)$ and $l_j\mid(u_l^s-1)$.
	
	Write $a^{(k)}_{u_k,j,s}$ and $a^{(l)}_{u_l,j,s}$ for the coefficients defined by Equation~\eqref{eq:cycle-coefficient} with the reduced periods. Then
	\[
	a_{u,j,s}\equiv (l/l_j)a^{(k)}_{u_k,j,s}\pmod{k},\qquad
	a_{u,j,s}\equiv (k/k_j)a^{(l)}_{u_l,j,s}\pmod{l}.
	\]
	Since $l/l_j$ is coprime to $k$ and $k/k_j$ is coprime to $l$, for every $d_k\mid k$ and $d_l\mid l$ we have
	\[
	\Phi(a_{u,j,s},d_kd_l)=\Phi(a^{(k)}_{u_k,j,s},d_k)\Phi(a^{(l)}_{u_l,j,s},d_l).
	\]
	Here we use the multiplicativity of $\Phi(a,d)$ in $d$ and its dependence on $\gcd(a,d)$ alone for fixed $d$. Every divisor of $m$ can be written uniquely as $d_kd_l$. By the multiplicativity of $\phi$, the defining sum for $\mathcal F_m$ therefore factors as
	\[
	\mathcal F_m(u,\mathcal P)=\mathcal F_k(u_k,\mathcal P)\mathcal F_l(u_l,\mathcal P).
	\]
	Summing over the admissible units and using the above bijection completes the proof.
\end{proof}

\begin{remark}
	Let $m=\prod_{i=1}^t p_i^{e_i}$ be the prime power decomposition of $m$. By repeated application of Theorem~\ref{prop:sum-F-multiplicative}, setting $k_i=p^{e_i}$, we obtain 
	\[
	\sum_{u\in\mathcal U_{\mathcal P}^m}\mathcal F_m(u,\mathcal P)
	=\prod_{i=1}^t\left(\sum_{u_i\in\mathcal U_{\mathcal P}^{k_i}}\mathcal F_{k_i}(u_i,\mathcal P)\right),
	\]
	where the periods are reduced as in Theorem~\ref{prop:sum-F-multiplicative}.

    In evaluating the factor corresponding to $p_i^{e_i}$,
    we may omit any block whose reduced period is $1$.
    Indeed, such a block imposes no restriction on $u_i$.
    Moreover, for each cycle in this block the corresponding
    coefficient is divisible by $p_i^{e_i}$. Hence, for each
    $d\mid p_i^{e_i}$, the cycle contributes a factor $\phi(d)$
    to the product in~\eqref{eq:Fm}, which cancels the factor
    $\phi(d)^{-1}$ arising from the cycle count.
    Blocks with equal reduced periods greater than $1$ are
    still kept separate.
\end{remark}

We now turn to the case where $m=p^e$ is a prime power.
We show that for odd primes $p$, the computation of
$\sum_{u\in\mathcal U_{\mathcal P}^m}\mathcal F_m(u,\mathcal P)$
reduces to the computation of
$|\mathcal U_{\mathcal P}^m|$ and $\mathcal F_m(1,\mathcal P)$.
For powers of $2$, we establish a partial reduction.

For a prime $p$ and a positive integer $a$, let $\nu_p(a)$
denote the $p$-adic valuation of $a$, that is, the largest
non-negative integer $k$ such that $p^k\mid a$.
We first establish an arithmetic identity that will be used
to simplify the coefficients $a_{u,j,s}$.

\begin{lemma}\label{lem:geometric-sum-valuation}
	Let $p$ be a prime and let $u$ and $s$ be positive integers.
	Suppose that either
	\begin{enumerate}[(i)]
		\item $p$ is odd and $u\equiv 1\pmod p$, or
		\item $p=2$ and $u\equiv 1\pmod 4$.
	\end{enumerate}
	Then
	\[
	\nu_p(1+u+\cdots+u^{s-1})=\nu_p(s).
	\]
\end{lemma}

\begin{proof}
	If $u=1$, the statement is immediate.
	Suppose that $u>1$.
	By the Lifting the Exponent Lemma
	\cite{Carmichael1909,Lucas1878}, under either of the
	assumptions (i) and (ii), we have
	\[
	\nu_p(u^s-1)=\nu_p(u-1)+\nu_p(s).
	\]
	Consequently,
	\[
	\nu_p(1+u+\cdots+u^{s-1})
	=\nu_p(u^s-1)-\nu_p(u-1)
	=\nu_p(s).\qedhere
	\]
\end{proof}

We now apply Lemma~\ref{lem:geometric-sum-valuation}
to the function $\mathcal F_m(u,\mathcal P)$, see equation \eqref{eq:Fm}.

\begin{lemma}\label{lem:mu(u-1)notzero}
	Let $m=p^e$, where $p$ is a prime and $e\geq1$,
	and let $\mathcal P\preceq\mathcal P_\sigma$.
	Let $u\in\mathcal U_{\mathcal P}^m$ and suppose that either
	\begin{enumerate}[(i)]
		\item $p$ is odd and $u\equiv1\pmod p$, or
		\item $p=2$, $e\geq2$, and $u\equiv1\pmod4$.
	\end{enumerate}
	Then
	\[
	\mathcal F_m(u,\mathcal P)=\mathcal F_m(1,\mathcal P).
	\]
\end{lemma}

\begin{proof}
	By Lemma~\ref{lem:geometric-sum-valuation},
	for each $j$ and $s$ we have
	\[
	\nu_p(a_{u,j,s})
	=\nu_p(s)+e-\nu_p(m_j)
	=\nu_p(a_{1,j,s}).
	\]
	Since every divisor $d$ of $m$ is a power of $p$,
	it follows that
	\[
	\gcd(a_{u,j,s},d)=\gcd(a_{1,j,s},d).
	\]
	Consequently, by the definition of the von Sterneck function,
	\[
	\Phi(a_{u,j,s},d)=\Phi(a_{1,j,s},d)
	\]
	for all $j$, $s$ and $d\mid m$.
	Substituting these equalities into the definition of
	$\mathcal F_m(u,\mathcal P)$ yields
	\[
	\mathcal F_m(u,\mathcal P)=\mathcal F_m(1,\mathcal P).\qedhere
	\]
\end{proof}

For odd prime powers, Lemmas~\ref{lem:mu(u-1)=0}
and~\ref{lem:mu(u-1)notzero} together determine
the value of $\mathcal F_m(u,\mathcal P)$ for every
$u\in\mathcal U_{\mathcal P}^m$.

\begin{theorem}\label{thm:formula-odd-prime-power}
	Let $m=p^e$, where $p$ is an odd prime and $e\geq1$,
	and let $\mathcal P\preceq\mathcal P_\sigma$.
	Put $h=\gcd(|\mathcal U_{\mathcal P}^m|,p^{e-1})$.
	Then
	\[
	\sum_{u\in\mathcal U_{\mathcal P}^m}\mathcal F_m(u,\mathcal P)
	=m\bigl(|\mathcal U_{\mathcal P}^m|-h\bigr)
	+h\mathcal F_m(1,\mathcal P).
	\]
\end{theorem}

\begin{proof}
	By Lemmas~\ref{lem:mu(u-1)=0}
	and~\ref{lem:mu(u-1)notzero}, we have
	\[
	\mathcal F_m(u,\mathcal P)=
	\begin{cases}
		m, & \text{if }u\not\equiv1\pmod p,\\
		\mathcal F_m(1,\mathcal P), & \text{if }u\equiv1\pmod p.
	\end{cases}
	\]
	Let $K$ be the kernel of the reduction homomorphism
	from $\mathbb Z_m^*$ onto $\mathbb Z_p^*$.
	Then $|K|=p^{e-1}$, and since $\mathbb Z_m^*$ is cyclic,
	\[
	|\mathcal U_{\mathcal P}^m\cap K|
	=\gcd(|\mathcal U_{\mathcal P}^m|,p^{e-1})=h.
	\]
	Consequently,
	\[
	\sum_{u\in\mathcal U_{\mathcal P}^m}\mathcal F_m(u,\mathcal P)
	=m\bigl(|\mathcal U_{\mathcal P}^m|-h\bigr)
	+h\mathcal F_m(1,\mathcal P).\qedhere
	\]
\end{proof}

It remains to determine the cardinality of
$\mathcal U_{\mathcal P}^m$ without explicitly enumerating
its elements.

\begin{proposition}\label{U-P}
	Let $m=p^e$, where $p$ is an odd prime, and let
	$m_j=p^{e_j}$ with $1\leq e_j\leq e$ for
	$j=1,\ldots,\ell$.
	Let $\mathcal P\preceq\mathcal P_\sigma$ and put
	$g_j=\gcd\{s:c_{s,j}>0\}$ for each $j$.
	Then
	\[
	|\mathcal U_{\mathcal P}^m(j)|
	=p^{e-e_j}\gcd(g_j,\phi(p^{e_j}))
	\]
	and
	\[
	|\mathcal U_{\mathcal P}^m|
	=\gcd_{1\leq j\leq\ell}
	\left\{p^{e-e_j}\gcd(g_j,\phi(p^{e_j}))\right\}.
	\]
\end{proposition}

\begin{proof}
	For each $j$, the conditions
	$u^s\equiv1\pmod{p^{e_j}}$ for all $s$ such that
	$c_{s,j}>0$ are equivalent to
	$u^{g_j}\equiv1\pmod{p^{e_j}}$.
	Indeed, these conditions are equivalent to the order
	of $u$ modulo $p^{e_j}$ dividing $g_j$.
	Hence
	\[
	\mathcal U_{\mathcal P}^m(j)
	=\{u\in\mathbb Z_m^*:u^{g_j}\equiv1\pmod{p^{e_j}}\}.
	\]
	Since $\mathbb Z_{p^{e_j}}^*$ is cyclic, the equation
	$v^{g_j}=1$ in $\mathbb Z_{p^{e_j}}^*$ has exactly
	$\gcd(g_j,\phi(p^{e_j}))$ solutions.
	By Lemma~\ref{prop:(Zn,Zm)}, the reduction homomorphism
	from $\mathbb Z_m^*$ onto $\mathbb Z_{p^{e_j}}^*$
	is surjective, and its kernel has order $p^{e-e_j}$.
	Consequently,
	\[
	|\mathcal U_{\mathcal P}^m(j)|
	=p^{e-e_j}\gcd(g_j,\phi(p^{e_j})).
	\]
	
	Since $\mathbb Z_m^*$ is cyclic and
	$\mathcal U_{\mathcal P}^m
	=\bigcap_{j=1}^{\ell}\mathcal U_{\mathcal P}^m(j)$,
	we obtain
	\[
	|\mathcal U_{\mathcal P}^m|
	=\gcd_{1\leq j\leq\ell}
	|\mathcal U_{\mathcal P}^m(j)|
	=\gcd_{1\leq j\leq\ell}
	\left\{p^{e-e_j}\gcd(g_j,\phi(p^{e_j}))\right\}.
	\qedhere
	\]
\end{proof}

We now consider the case where $m$ is a power of $2$.
Unlike the odd prime power case,
Lemma~\ref{lem:mu(u-1)notzero} determines the value of
$\mathcal F_m(u,\mathcal P)$ only for units
congruent to $1$ modulo $4$.

\begin{proposition}\label{thm:formulaevenprime}
	Let $m=2^e$, where $e\geq2$, and let
	$\mathcal P\preceq\mathcal P_\sigma$.
	Put
	\[
	h=|\{u\in\mathcal U_{\mathcal P}^m:u\equiv1\pmod4\}|.
	\]
	Then
	\[
	\sum_{u\in\mathcal U_{\mathcal P}^m}\mathcal F_m(u,\mathcal P)
	=h\mathcal F_m(1,\mathcal P)
	+\sum_{\substack{u\in\mathcal U_{\mathcal P}^m\\
			u\equiv3\pmod4}}\mathcal F_m(u,\mathcal P).
	\]
\end{proposition}

\begin{proof}
	Since $e\geq2$, every unit in $\mathbb Z_m^*$
	is congruent to either $1$ or $3$ modulo $4$.
	By Lemma~\ref{lem:mu(u-1)notzero}, we have
	$\mathcal F_m(u,\mathcal P)=\mathcal F_m(1,\mathcal P)$
	for every $u\in\mathcal U_{\mathcal P}^m$
	such that $u\equiv1\pmod4$.
	The statement follows by splitting the sum according
	to these two congruence classes.
\end{proof}

To apply Proposition~\ref{thm:formulaevenprime},
we need to determine the cardinality of
$\mathcal U_{\mathcal P}^m$ and the number of its
elements in each of the two congruence classes modulo $4$.

\begin{proposition}\label{U-P-even}
	Let $m=2^e$, where $e\geq2$, and let
	$m_j=2^{e_j}$ with $1\leq e_j\leq e$ for
	$j=1,\ldots,\ell$.
	Let $\mathcal P\preceq\mathcal P_\sigma$ and put
	$g_j=\gcd\{s:c_{s,j}>0\}$ for each $j$.
	Define
	\[
	E_j=
	\begin{cases}
		2, & \text{if }e_j=1,\\
		\gcd(g_j,2), & \text{if }e_j\geq2,
	\end{cases}
	\]
	and
	\[
	H_j=
	\begin{cases}
		2^{e-2}, & \text{if }e_j=1,\\
		2^{e-e_j}\gcd(g_j,2^{e_j-2}), & \text{if }e_j\geq2.
	\end{cases}
	\]
	Then
	\[
	|\mathcal U_{\mathcal P}^m(j)|=E_jH_j.
	\]
	Putting
	\[
	E_{\mathcal P}=\gcd(E_1,\ldots,E_\ell),
	\qquad
	H_{\mathcal P}=\gcd(H_1,\ldots,H_\ell)
	\]
	we obtain
	\[
	|\mathcal U_{\mathcal P}^m|=E_{\mathcal P}H_{\mathcal P}.
	\]
	Moreover,
	\[
	|\{u\in\mathcal U_{\mathcal P}^m:u\equiv1\pmod4\}|
	=H_{\mathcal P}
	\]
	and
	\[
	|\{u\in\mathcal U_{\mathcal P}^m:u\equiv3\pmod4\}|
	=(E_{\mathcal P}-1)H_{\mathcal P}.
	\]
\end{proposition}

\begin{proof}
	As in the proof of Proposition~\ref{U-P}, we have
	\[
	\mathcal U_{\mathcal P}^m(j)
	=\{u\in\mathbb Z_m^*:u^{g_j}\equiv1\pmod{2^{e_j}}\}.
	\]
	Since $e\geq2$, the group $\mathbb Z_m^*$ admits
	the direct product decomposition
	\[
	\mathbb Z_m^*=\langle-1\rangle\times\langle5\rangle
	\cong\mathbb Z_2\times\mathbb Z_{2^{e-2}}.
	\]
	Thus every $u\in\mathbb Z_m^*$ can be written uniquely
	in the form $u=(-1)^\varepsilon5^k$, where
	$\varepsilon\in\{0,1\}$ and $k\in\mathbb Z_{2^{e-2}}$.
	
	If $e_j=1$, the congruence
	$u^{g_j}\equiv1\pmod{2^{e_j}}$ is satisfied by every
	unit modulo $m$. Hence both cyclic factors are
	unrestricted, and their orders are $E_j=2$ and
	$H_j=2^{e-2}$, respectively.
	
	Suppose that $e_j\geq2$. By the analogous direct
	product decomposition of $\mathbb Z_{2^{e_j}}^*$,
	the congruence $u^{g_j}\equiv1\pmod{2^{e_j}}$
	is equivalent to the conditions
	\[
	g_j\varepsilon\equiv0\pmod2,
	\qquad
	g_jk\equiv0\pmod{2^{e_j-2}}.
	\]
	The first condition has $\gcd(g_j,2)$ solutions
	for $\varepsilon$, whereas the second has
	$\gcd(g_j,2^{e_j-2})$ solutions modulo $2^{e_j-2}$.
	Each of the latter solutions has $2^{e-e_j}$
	lifts modulo $2^{e-2}$.
	Consequently, the two conditions define subgroups
	of $\langle-1\rangle$ and $\langle5\rangle$
	of orders $E_j$ and $H_j$, respectively.
	In particular,
	\[
	|\mathcal U_{\mathcal P}^m(j)|=E_jH_j.
	\]
	
	Since
	$\mathcal U_{\mathcal P}^m
	=\bigcap_{j=1}^{\ell}\mathcal U_{\mathcal P}^m(j)$
	and both factors in the direct product decomposition
	are cyclic, the corresponding intersections have
	orders $E_{\mathcal P}$ and $H_{\mathcal P}$.
	Therefore,
	\[
	|\mathcal U_{\mathcal P}^m|=E_{\mathcal P}H_{\mathcal P}.
	\]
	
	Finally, since $5^k\equiv1\pmod4$, we have
	$u\equiv1\pmod4$ if $\varepsilon=0$ and
	$u\equiv3\pmod4$ if $\varepsilon=1$.
	The first value of $\varepsilon$ is always admissible,
	whereas the second is admissible if and only if
	$E_{\mathcal P}=2$.
	In either case, there are $H_{\mathcal P}$
	admissible values of $k$.
	This proves the remaining two equalities.
\end{proof}

\begin{corollary}\label{cor:even-prime-power}
	Let $m=2^e$, where $e\geq2$, and let
	$\mathcal P\preceq\mathcal P_\sigma$.
	With the notation of Proposition~\ref{U-P-even},
	we have
	\[
	\sum_{u\in\mathcal U_{\mathcal P}^m}\mathcal F_m(u,\mathcal P)
	=H_{\mathcal P}\mathcal F_m(1,\mathcal P)
	+\sum_{\substack{u\in\mathcal U_{\mathcal P}^m\\
			u\equiv3\pmod4}}\mathcal F_m(u,\mathcal P).
	\]
	If $E_{\mathcal P}=1$, then
	\[
	\sum_{u\in\mathcal U_{\mathcal P}^m}\mathcal F_m(u,\mathcal P)
	=|\mathcal U_{\mathcal P}^m|\mathcal F_m(1,\mathcal P).
	\]
\end{corollary}

\begin{proof}
	The first equality follows from
	Propositions~\ref{thm:formulaevenprime} and~\ref{U-P-even}.
	If $E_{\mathcal P}=1$, then every element of
	$\mathcal U_{\mathcal P}^m$ is congruent to $1$ modulo $4$
	and $|\mathcal U_{\mathcal P}^m|=H_{\mathcal P}$.
	Hence the second equality follows.
\end{proof}

By Theorem~\ref{prop:sum-F-multiplicative}, the computation
of the inner sum in the General Enumeration Theorem
reduces to computations over prime powers.
For odd prime powers, Theorem~\ref{thm:formula-odd-prime-power}
and Proposition~\ref{U-P} reduce this computation to the
evaluation of $\mathcal F_m(1,\mathcal P)$.
For powers of $2$, Proposition~\ref{U-P-even} and
Corollary~\ref{cor:even-prime-power} provide an analogous
reduction for units congruent to $1$ modulo $4$.
Thus, among the prime power factors, only the contribution
of units congruent to $3$ modulo $4$ for $m=2^e$ with
$e\geq2$ may require individual evaluation.

\subsection{Cyclic actions of prime order}
\label{subsec:prime-order}

Suppose that $m=p$ is a prime. Then all the periods are equal
to $p$ and $\sigma=(0;p^r)$. In this case, the reduction
of the inner sum obtained in Subsection~\ref{subsec:decomposition}
can be complemented by an explicit summation over the partitions
of $r$. We first record a restriction on the cycle lengths.

\begin{corollary}\label{cor:primecharacterization}
	Let $m=p$ be a prime number.
	Let $u \in \mathbb{Z}_{p}^*$ and
	$\alpha \in \symg{\mathcal{P}_{\sigma}, r}$
	such that $\mathrm{Fix}(u^{-1},\alpha)$ is non-empty.
	If $\|u\| = d \geq 2$, then the following hold:
	\begin{enumerate}[(i)]
		\item Every cycle of $\alpha$ has length divisible
		by $d$. In particular, $\alpha$ has no fixed points.
		
		\item $d\mid r$.
	\end{enumerate}
\end{corollary}

\begin{proof}
	\hfill
	\begin{enumerate}[(i)]
		\item Since $m=p$, all periods of $\sigma$ are equal
		to $p$. Hence, by Lemma~\ref{lemma:Zn}(iv), the length
		of every cycle of $\alpha$ is divisible by
		$d=\|u\|_p$. In particular, $\alpha$ has no fixed points.
		
		\item Since $r$ is the sum of the lengths of all cycles
		of $\alpha$, it follows from (i) that $d\mid r$.\qedhere
	\end{enumerate}
\end{proof}

To evaluate the sums over cycle types in the prime case, we use the following identity. For a positive integer $k$, write $\mathcal Q\vdash k$ to denote an integer partition of $k$.
Let $k\geq 1$ be an integer and $x$ be a variable. Then the following identity holds: 
\begin{equation}\label{sumpartitionformula}
	\sum_{\mathcal Q\,\vdash\, k}
	\frac{x^{\cyc{\mathcal Q}}}
	{\prod_{s=1}^{k}s^{c_s}c_s!}
	=
	\binom{x+k-1}{k},
\end{equation}
where the sum runs over all partitions $\mathcal Q$ of $k$, $c_s$ denotes the number of parts of size $s$, and $\cyc{\mathcal Q}=\sum_{s=1}^{k}c_s$.
Indeed, the generating function of the left-hand side is
\[
\prod_{s=1}^{\infty}
\left(\sum_{c_s=0}^{\infty}
\frac{1}{c_s!}\left(\frac{xt^s}{s}\right)^{c_s}\right)
=
\exp\left(x\sum_{s=1}^{\infty}\frac{t^s}{s}\right)
=(1-t)^{-x}.
\]
Comparing the coefficients of $t^k$ gives
Equation~\eqref{sumpartitionformula}.

\begin{theorem}\label{thm:formula-prime-unified}
	Let $p$ be a prime, and let $\Theta$ be the abstract group with planar signature $\sigma=(0;p^r)$, where $r\geq1$. Then the number of orbits of $\Epi{\Theta,\mathbb Z_p}$ under the action of $\mathbb Z_p^*\times\symg{\mathcal P_\sigma,r}$ is given by
	\[
	\begin{aligned}
		\left|\frac{\Epi{\Theta,\mathbb{Z}_p}}
		{\mathbb{Z}_p^*\times\symg{\mathcal{P}_\sigma,r}}\right|
		&=\frac{1}{p(p-1)}\binom{p+r-2}{r}+\frac{A_p(r)}{p}\\
		&+\frac{1}{p-1}
		\sum_{\substack{d\mid\gcd(r,p-1)\\d>1}}
		\phi(d)\binom{\frac{p-1}{d}+\frac rd-1}{\frac rd}
	\end{aligned}
	\]
	where
	\[
	A_p(r)=
	\begin{cases}
		1, & p\mid r,\\
		-1, & p\mid(r-1),\\
		0, & \text{otherwise}.
	\end{cases}
	\]
\end{theorem}

\begin{proof}
	We have $\ell=1$. Let $\mathcal P\preceq\mathcal P_\sigma$ and put $g_{\mathcal P}=\gcd\{s:c_{s,1}>0\}$. Since $\mathbb Z_p^*$ is cyclic of order $p-1$, we have $u\in\mathcal U_{\mathcal P}^{p}$ if and only if $u^{g_{\mathcal P}}=1$. Thus $|\mathcal U_{\mathcal P}^{p}|=\gcd(g_{\mathcal P},p-1)$.
	
	Moreover, $u-1\in\mathbb Z_p^*$ if and only if $u\neq1$. By Lemma~\ref{lem:mu(u-1)=0}, we have $\mathcal F_p(u,\mathcal P)=p$ for every $u\in\mathcal U_{\mathcal P}^{p}$ with $u\neq1$. Consequently,
	\[
	\sum_{\substack{u\in\mathcal U_{\mathcal P}^{p}\\u\neq1}}\mathcal F_p(u,\mathcal P)
	=p\left(\gcd(g_{\mathcal P},p-1)-1\right).
	\]
	
	On the other hand, since $a_{1,1,s}=s$, we obtain
	\[
	\begin{aligned}
		\mathcal F_p(1,\mathcal P)
		&=\sum_{d\mid p}\phi(d)^{1-\cyc{\mathcal P}}
		\prod_{s=1}^r\Phi(s,d)^{c_{s,1}}\\
		&=1+(p-1)^{1-\cyc{\mathcal P}}
		\prod_{s=1}^r\Phi(s,p)^{c_{s,1}}.
	\end{aligned}
	\]
	
	Therefore, by Theorem~\ref{thm:mainformula},
	\[
	\begin{aligned}
		\left|\frac{\Epi{\Theta,\mathbb{Z}_p}}
		{\mathbb{Z}_p^*\times\symg{\mathcal{P}_\sigma,r}}\right|
		&=\frac{1}{p(p-1)}
		\sum_{\mathcal P\preceq\mathcal P_\sigma}
		\frac{(p-1)^{\cyc{\mathcal P}}}
		{\prod_{s=1}^r s^{c_{s,1}}c_{s,1}!}\\
		&\quad\times
		\left[
		p\left(\gcd(g_{\mathcal P},p-1)-1\right)
		+\mathcal F_p(1,\mathcal P)
		\right].
	\end{aligned}
	\]
	
	Using the identity
	\[
	\gcd(g_{\mathcal P},p-1)-1
	=\sum_{\substack{d\mid\gcd(g_{\mathcal P},p-1)\\d>1}}\phi(d)
	\]
	and the above value of $\mathcal F_p(1,\mathcal P)$, we get
	\[
	\begin{aligned}
		\left|\frac{\Epi{\Theta,\mathbb{Z}_p}}
		{\mathbb{Z}_p^*\times\symg{\mathcal{P}_\sigma,r}}\right|
		&=\frac{1}{p-1}
		\sum_{\substack{d\mid(p-1)\\d>1}}\phi(d)\sum_{\substack{\mathcal P\preceq\mathcal P_\sigma\\
				d\mid s\text{ if }c_{s,1}>0}}
		\frac{(p-1)^{\cyc{\mathcal P}}}
		{\prod_{s=1}^r s^{c_{s,1}}c_{s,1}!}\\
		&\quad+\frac{1}{p(p-1)}
		\sum_{\mathcal P\preceq\mathcal P_\sigma}
		\frac{(p-1)^{\cyc{\mathcal P}}}
		{\prod_{s=1}^r s^{c_{s,1}}c_{s,1}!}+\frac{1}{p}
		\sum_{\mathcal P\preceq\mathcal P_\sigma}
		\frac{\prod_{s=1}^r\Phi(s,p)^{c_{s,1}}}
		{\prod_{s=1}^r s^{c_{s,1}}c_{s,1}!}.
	\end{aligned}
	\]
	
	We now evaluate these three sums separately. For a fixed divisor $d>1$ of $p-1$, the inner sum in the first term vanishes unless $d\mid r$. If $d\mid r$, dividing the size of every part of $\mathcal P$ by $d$ gives a partition $\mathcal Q$ of $r/d$, with $\cyc{\mathcal Q}=\cyc{\mathcal P}$. Thus, by Equation~\ref{sumpartitionformula},
	\[
	\begin{aligned}
		&\sum_{\substack{\mathcal P\preceq\mathcal P_\sigma\\
				d\mid s\text{ if  }c_{s,1}>0}}
		\frac{(p-1)^{\cyc{\mathcal P}}}
		{\prod_{s=1}^r s^{c_{s,1}}c_{s,1}!}=
		\sum_{\mathcal Q\,\,\vdash\,\,r/d}
		\frac{\left(\frac{p-1}{d}\right)^{\cyc{\mathcal Q}}}
		{\prod_{s=1}^{r/d}s^{c_s}c_s!}
		=\binom{\frac{p-1}{d}+\frac rd-1}{\frac rd}.
	\end{aligned}
	\]
	Similarly, Equation~\ref{sumpartitionformula} gives
	\[
	\sum_{\mathcal P\preceq\mathcal P_\sigma}
	\frac{(p-1)^{\cyc{\mathcal P}}}
	{\prod_{s=1}^r s^{c_{s,1}}c_{s,1}!}
	=\binom{p+r-2}{r}.
	\]
	
	It remains to evaluate the third sum. For this, consider the generating function
	\[
	G(x)=\sum_{k=0}^{\infty}
	\left(
	\sum_{\mathcal Q\vdash k}
	\frac{\prod_{s=1}^k\Phi(s,p)^{c_s}}
	{\prod_{s=1}^k s^{c_s}c_s!}
	\right)x^k,
	\]
	where the empty partition contributes $1$ when $k=0$.
	
	Since every partition of $k$ is determined by nonnegative integers $c_1,c_2,\ldots$ satisfying $\sum_{s\geq1}sc_s=k$, we obtain
	\[
	\begin{aligned}
		G(x)
		&=\prod_{s=1}^{\infty}
		\left(
		\sum_{c_s=0}^{\infty}
		\frac{1}{c_s!}
		\left(\frac{\Phi(s,p)x^s}{s}\right)^{c_s}
		\right)\\
		&=\exp\left(\sum_{s=1}^{\infty}
		\frac{\Phi(s,p)}{s}x^s\right).
	\end{aligned}
	\]
	
	Now, for every prime $p$, we have
	\[
	\Phi(s,p)=
	\begin{cases}
		p-1, & p\mid s,\\
		-1, & p\nmid s.
	\end{cases}
	\]
	Consequently,
	\[
	\begin{aligned}
		\sum_{s=1}^{\infty}\frac{\Phi(s,p)}{s}x^s
		&=-\sum_{s=1}^{\infty}\frac{x^s}{s}
		+p\sum_{j=1}^{\infty}\frac{x^{pj}}{pj}\\
		&=\log(1-x)-\log(1-x^p).
	\end{aligned}
	\]
	Therefore,
	\[
	\begin{aligned}
		G(x)
		&=\frac{1-x}{1-x^p}\\
		&=(1-x)(1+x^p+x^{2p}+\cdots)\\
		&=1-x+x^p-x^{p+1}+x^{2p}-x^{2p+1}+\cdots.
	\end{aligned}
	\]
	Comparing the coefficients of $x^r$, we obtain
	\[
	\sum_{\mathcal P\preceq\mathcal P_\sigma}
	\frac{\prod_{s=1}^r\Phi(s,p)^{c_{s,1}}}
	{\prod_{s=1}^r s^{c_{s,1}}c_{s,1}!}
	=
	\begin{cases}
		1, & p\mid r,\\
		-1, & p\mid(r-1),\\
		0, & \text{otherwise}.
	\end{cases}
	\]
	
	Combining the three sums gives
	\[
	\begin{aligned}
		\left|\frac{\Epi{\Theta,\mathbb{Z}_p}}
		{\mathbb{Z}_p^*\times\symg{\mathcal{P}_\sigma,r}}\right|
		&=\frac{1}{p(p-1)}\binom{p+r-2}{r}+\frac{A_p(r)}{p}\\
		&+\frac{1}{p-1}
		\sum_{\substack{d\mid\gcd(r,p-1)\\d>1}}
		\phi(d)\binom{\frac{p-1}{d}+\frac rd-1}{\frac rd}
	\end{aligned}
	\]
	This completes the proof.
\end{proof}

By Theorem~\ref{thm:cyclic-actions-enumeration}, this formula
	also counts the equivalence classes of cyclic actions of
	$\mathbb Z_p$ with hyperbolic quotient signature $(\gamma;p^r)$.
	It coincides with the coefficient of $z^r$ in the generating
	function $G_p(z)$ given by Harvey~\cite[p.~397]{Harvey1971},
	who attributes the result to Lloyd.

\begin{remark}\label{rem:circular-binomial}
The third term in the formula of
Theorem~\ref{thm:formula-prime-unified}
is related to the circular binomial coefficients $T(k,r)$
appearing in OEIS A047996\footnote{The On-Line Encyclopedia
	of Integer Sequences (OEIS), Sequence A047996.
	\url{https://oeis.org/A047996}.}.
These coefficients count the number of binary necklaces
of length $k$ with exactly $r$ black beads and $k-r$
white beads, where $0\leq r\leq k$. Recall that
	\[
	T(k,r)=\frac{1}{k}
	\sum_{d\mid\gcd(k,r)}
	\phi(d)\binom{k/d}{r/d}.
	\]
	Taking $k=p+r-1$ and using
	$\gcd(p+r-1,r)=\gcd(p-1,r)$, we obtain
	\[
	\begin{aligned}
		&\frac{1}{p-1}
		\sum_{\substack{d\mid\gcd(r,p-1)\\d>1}}
		\phi(d)\binom{\frac{p-1}{d}+\frac rd-1}{\frac rd}\\
		&\quad=
		T(p+r-1,r)
		-\frac{1}{p-1}\binom{p+r-2}{r}.
	\end{aligned}
	\]
	Here we use the identity
	\[
	\binom{\frac{p-1}{d}+\frac rd-1}{\frac rd}
	=\frac{p-1}{p+r-1}\binom{\frac{p+r-1}{d}}{\frac rd}.
	\]
	Combining this identity with the remaining terms
	in Theorem~\ref{thm:formula-prime-unified}, we get
	\[
	\begin{aligned}
		\left|\frac{\Epi{\Theta,\mathbb{Z}_p}}
		{\mathbb{Z}_p^*\times\symg{\mathcal P_\sigma,r}}\right|
		&=T(p+r-1,r)
		-\frac{1}{p-1}\binom{p+r-2}{r}\\
		&\quad+\frac{1}{p(p-1)}\binom{p+r-2}{r}
		+\frac{A_p(r)}{p}\\
		&=
		T(p+r-1,r)
		-\frac{1}{p}\left(
		\binom{p+r-2}{r}-A_p(r)
		\right).
	\end{aligned}
	\]
\end{remark}

\begin{corollary}\label{thm:formulap=2}
	Let $\Theta$ be the abstract group with planar signature $\sigma=(0;2^r)$, where $r\geq1$. Then
	\[
	\left|\frac{\Epi{\Theta,\mathbb{Z}_2}}
	{\mathbb{Z}_2^*\times\symg{\mathcal{P}_\sigma,r}}\right|
	=
	\begin{cases}
		1, & \text{if }r\text{ is even},\\
		0, & \text{if }r\text{ is odd}.
	\end{cases}
	\]
\end{corollary}

\begin{proof}
	Setting $p=2$ in Theorem~\ref{thm:formula-prime-unified}, we have $\gcd(r,p-1)=1$, so the sum over $d>1$ is zero. Moreover,
	\[
	\frac{1}{p(p-1)}\binom{p+r-2}{r}
	=\frac12\binom rr=\frac12.
	\]
	Since $A_2(r)=1$ if $r$ is even and $-1$ otherwise, we obtain
	\[
	\left|\frac{\Epi{\Theta,\mathbb{Z}_2}}
	{\mathbb{Z}_2^*\times\symg{\mathcal{P}_\sigma,r}}\right|
	=\frac12+\frac{A_2(r)}2
	=
	\begin{cases}
		1, & \text{if }r\text{ is even},\\
		0, & \text{if }r\text{ is odd}.
	\end{cases}\qedhere
	\]
\end{proof}

\subsection{Uniform signatures with period a prime power}
\label{subsec:uniform}

In Subsection~\ref{subsec:prime-order}, the equality of all the
periods was a consequence of the primality of $m$.
We now retain this condition on the periods and allow
$m=p^e$, where $p$ is a prime and $e\geq1$.
To extend Theorem~\ref{thm:formula-prime-unified} to this case,
we first determine the orbits under the symmetric group.
We shall then use Lemma~\ref{lem:geometric-sum-valuation}
to count those orbits which are fixed by a given unit.

Let $\Theta$ be the abstract group with planar signature
$\sigma=(0;m^r)$, where $r\geq1$. Put
\[
N_m(r)=\left|\frac{\Epi{\Theta,\mathbb Z_m}}
{\mathbb Z_m^*\times\symg{\mathcal P_\sigma,r}}\right|.
\]
Since $\ell=1$, we have $\symg{\mathcal P_\sigma,r}=\symg{r}$.
An element of $\Epi{\Theta,\mathbb Z_m}$ is determined by the
images of the canonical generators. These form an $r$-tuple
of units in $\mathbb Z_m$ whose sum is zero. Conversely, each
such $r$-tuple determines an order-preserving epimorphism,
since each unit generates the additive group $\mathbb Z_m$.

Two such $r$-tuples belong to the same orbit under $\symg{r}$
if and only if each unit occurs in both of them with the same
multiplicity. For instance, for $m=9$ the triples $(1,1,7)$,
$(1,7,1)$ and $(7,1,1)$ form a single orbit.
Denoting by $n_x$ the multiplicity of $x$, we may thus identify
the set of orbits under $\symg{r}$ with the set of multisets
\[
\mathcal M_m(r)=\left\{(n_x)_{x\in\mathbb Z_m^*}\ \middle|\
n_x\in\mathbb Z_{\geq0},\quad \sum_x n_x=r,\quad
\sum_x xn_x=0\text{ in }\mathbb Z_m\right\}.
\]
Since the actions of $\mathbb Z_m^*$ and $\symg{r}$ commute,
$u\in\mathbb Z_m^*$ acts on $\mathcal M_m(r)$ as follows.
\[
u\colon (n_x)_{x\in\mathbb Z_m^*}
\longmapsto (n_{u^{-1}x})_{x\in\mathbb Z_m^*}.
\]
Hence, by Burnside's lemma,
\begin{equation}\label{eq:uniform-burnside}
N_m(r)=\frac{1}{\varphi(m)}\sum_{u\in\mathbb Z_m^*}
|\mathrm{Fix}_{\mathcal M_m(r)}(u)|.
\end{equation}
A multiset is fixed by $u$ if and only if its multiplicities
are constant on each coset of $\langle u\rangle$ in $\mathbb Z_m^*$.
This allows us to evaluate \eqref{eq:uniform-burnside} without
summing over the partitions of $r$.

Put $B_m(r)=|\mathcal M_m(r)|$ and denote by $[t^r]F(t)$
the coefficient of $t^r$ in the formal power series $F(t)$.

\begin{lemma}\label{lem:uniform-multisets}
With the above notation, we have
\[
B_{p^e}(r)=\frac1{p^e}\left[\binom{\varphi(m)+r-1}{r}+\sum_{j=1}^e\varphi(p^j)[t^r]
\left(\frac{1-t^{p^{j-1}}}{1-t^{p^j}}\right)^{p^{e-j}}\right].
\]
\end{lemma}

\begin{proof}
Put $\zeta=\exp(2\pi i/m)$. Expanding each factor below as
a geometric series and using the orthogonality of the
$m$th roots of unity, we obtain
\[
B_m(r)=\frac{1}{m}\sum_{k=0}^{m-1}[t^r]
\prod_{x\in\mathbb Z_m^*}(1-t\zeta^{kx})^{-1}.
\]
Indeed, the contribution of $(n_x)_{x\in\mathbb Z_m^*}$ with $\sum_x n_x=r$
is $m^{-1}\sum_{k=0}^{m-1}\zeta^{k\sum_x xn_x}$, which equals
one if $\sum_x xn_x=0$ in $\mathbb Z_m$ and zero otherwise.

For $k=0$ the coefficient is $\binom{\varphi(m)+r-1}{r}$.
If $k$ has additive order $p^j$, then each primitive
$p^j$th root of unity occurs precisely $p^{e-j}$ times
among the $\zeta^{kx}$, where $x\in\mathbb Z_m^*$.
Hence, by the formula for the $p^j$th cyclotomic polynomial,
\[
\prod_{x\in\mathbb Z_{p^e}^*}(1-t\zeta^{kx})=
\left(\frac{1-t^{p^j}}{1-t^{p^{j-1}}}\right)^{p^{e-j}}.
\]
Since there are $\varphi(p^j)$ elements of additive order
$p^j$ in $\mathbb Z_m$, the result follows.
\end{proof}

The coefficients occurring in Lemma~\ref{lem:uniform-multisets}
can be expressed in terms of binomial coefficients.

\begin{proposition}\label{prop:uniform-coefficient}
Let $1\leq j\leq e$, put $h=p^{e-j}$ and let
\[
C_j(r)=[t^r]\left(\frac{1-t^{p^{j-1}}}{1-t^{p^j}}\right)^h.
\]
If $p^{j-1}\nmid r$, then $C_j(r)=0$.
Otherwise, putting $s=r/p^{j-1}$, we have
\[
C_j(r)=\sum_{\substack{0\leq a\leq\min(h,s)\\a\equiv s\pmod p}}
(-1)^a\binom{h}{a}\binom{h+(s-a)/p-1}{(s-a)/p}.
\]
\end{proposition}

\begin{proof}
Putting $z=t^{p^{j-1}}$, we obtain
\[
\left(\frac{1-t^{p^{j-1}}}{1-t^{p^j}}\right)^h
=(1-z)^h(1-z^p)^{-h}
=\sum_{a=0}^h\sum_{b\geq0}(-1)^a
\binom{h}{a}\binom{h+b-1}{b}z^{a+pb}.
\]
Consequently, $C_j(r)=0$ unless $p^{j-1}\mid r$.
If $p^{j-1}\mid r$, the terms contributing to $C_j(r)$
are precisely those for which $a+pb=s$.
Substituting $b=(s-a)/p$ gives the required formula.
\end{proof}

For instance, if $p=3$, $e=2$, $j=1$ and $r=4$, then
$h=3$ and $s=4$. The only admissible value of $a$ is $1$.
Hence $C_1(4)=-\binom{3}{1}\binom{3}{1}=-9$.

For $j=e$ we have $h=1$. By
Proposition~\ref{prop:uniform-coefficient},
\[
C_e(r)=
\begin{cases}
A_p(r/p^{e-1}),&p^{e-1}\mid r,\\
0,&\text{otherwise},
\end{cases}
\]
where $A_p$ is defined in Theorem~\ref{thm:formula-prime-unified}.
In particular, for $e=1$, Lemma~\ref{lem:uniform-multisets} gives
\[
B_p(r)=\frac{1}{p}\left[\binom{p+r-2}{r}+(p-1)A_p(r)\right].
\]

\begin{theorem}\label{thm:uniform-odd}
Let $m=p^e$, where $p$ is an odd prime and $e\geq1$. Then
\begin{align*}
N_m(r)=\frac{1}{\varphi(m)}\bigg[&\sum_{\substack{d\mid\gcd(\varphi(m),r)\\d\text{ not a power of }p}}\varphi(d)\binom{\varphi(m)/d+r/d-1}{r/d}\\
&+\sum_{b=0}^{\min(e-1,\nu_p(r))}\varphi(p^b)B_{p^{e-b}}(r/p^b)\bigg].
\end{align*}
Here $1=p^0$ is regarded as a power of $p$.
\end{theorem}
\begin{proof}
Let $u\in\mathbb Z_m^*$ be of order $d$. Multiplication by $u$
induces $\varphi(m)/d$ cycles of length $d$ on $\mathbb Z_m^*$.
Thus a necessary condition for a multiset to be fixed by $u$
is that $d\mid r$. Suppose that this condition holds.

If $d$ is not a power of $p$, then $u\not\equiv1\pmod p$,
since the kernel of reduction modulo $p$ has order $p^{e-1}$.
Hence $u-1$ is a unit and
\[
(u-1)(1+u+\cdots+u^{d-1})=u^d-1=0
\quad\text{in }\mathbb Z_m.
\]
It follows that the sum of the elements of each cycle is zero.
The number of fixed multisets is therefore the number of ways
of expressing $r/d$ as an ordered sum of $\varphi(m)/d$ non-negative
integers, which is $\binom{\varphi(m)/d+r/d-1}{r/d}$.

Let now $d=p^b$. Since $\mathbb Z_m^*$ is cyclic,
$\langle u\rangle$ coincides with the kernel of reduction
modulo $p^{e-b}$, both subgroups being of order $p^b$.
Consequently, the cycles are indexed by the elements of
$\mathbb Z_{p^{e-b}}^*$. By Lemma~\ref{lem:geometric-sum-valuation},
for a positive integer representative of $u$ we have
\[
1+u+\cdots+u^{d-1}=p^bc,\qquad p\nmid c.
\]
Denote by $n_y$ the common multiplicity of the elements
of the cycle indexed by $y$. Since the sum of its elements
is $p^bcy$ modulo $p^e$, the required conditions are
\[
\sum_y n_y=r/p^b,\qquad \sum_y yn_y\equiv0\pmod{p^{e-b}}.
\]
Thus there are $B_{p^{e-b}}(r/p^b)$ fixed multisets.
Since $\mathbb Z_m^*$ contains $\varphi(d)$ elements of order
$d$ for each $d\mid \varphi(m)$, the assertion follows from
\eqref{eq:uniform-burnside}.
\end{proof}

\begin{corollary}\label{cor:uniform-necklaces}
For odd $p$, put $D_m(r)=\binom{\varphi(m)+r-1}{r}-B_m(r)$. Then
\[
N_m(r)=T(\varphi(m)+r,r)-\frac{1}{\varphi(m)}\sum_{b=0}^{\min(e-1,\nu_p(r))}\varphi(p^b)D_{p^{e-b}}(r/p^b),
\]
where $T(k,r)$ is the circular binomial coefficient of Remark~\ref{rem:circular-binomial}.
\end{corollary}
\begin{proof}
Since $\gcd(\varphi(m)+r,r)=\gcd(\varphi(m),r)$ and
\[
\binom{\varphi(m)/d+r/d-1}{r/d}
=\frac{\varphi(m)}{\varphi(m)+r}\binom{(\varphi(m)+r)/d}{r/d},
\]
we have
\[
\frac{1}{\varphi(m)}\sum_{d\mid\gcd(\varphi(m),r)}
\varphi(d)\binom{\varphi(m)/d+r/d-1}{r/d}=T(\varphi(m)+r,r).
\]
The result follows on comparing this sum with the formula
in Theorem~\ref{thm:uniform-odd}.
\end{proof}

In particular, if $p\nmid r$, only $D_{p^e}(r)/\varphi(m)$ is subtracted. For $e=1$ we recover Theorem~\ref{thm:formula-prime-unified} in the form
\[
N_p(r)=T(p+r-1,r)-\frac1p\left[\binom{p+r-2}{r}-A_p(r)\right].
\]
For $e=2$ we obtain
\[
N_{p^2}(r)=T(p(p-1)+r,r)-\frac{D_{p^2}(r)}{p(p-1)}
-\begin{cases}
D_p(r/p)/p,&p\mid r,\\
0,&p\nmid r.
\end{cases}
\]

We now turn to the case $p=2$.

\begin{theorem}\label{thm:uniform-even}
Let $m=2^e$, where $e\geq2$. If $r$ is odd then $N_{2^e}(r)=0$. Otherwise
\begin{align*}
N_{2^e}(r)=\frac{1}{2^{e-1}}\bigg[&\sum_{b=0}^{\min(e-2,\nu_2(r))}\varphi(2^b)B_{2^{e-b}}(r/2^b)\\
&+\binom{2^{e-2}+r/2-1}{r/2}\\
&+\sum_{b=1}^{\min(e-2,\nu_2(r)-1)}\varphi(2^b)\binom{2^{e-b-1}+r/2^b-1}{r/2^b}\bigg].
\end{align*}
An empty sum is zero.
\end{theorem}
\begin{proof}
Since each unit is odd, $\mathcal M_m(r)=\emptyset$ for odd $r$.
Suppose that $r$ is even. The subgroup
\[
H=\{u\in\mathbb Z_m^*:u\equiv1\pmod4\}
\]
is cyclic of order $2^{e-2}$. For $u\in H$ of order $2^b$,
the kernel of reduction modulo $2^{e-b}$ is contained in $H$
and has order $2^b$. Hence it coincides with $\langle u\rangle$.
Applying Lemma~\ref{lem:geometric-sum-valuation}(ii) as in
the proof of Theorem~\ref{thm:uniform-odd}, we obtain the first sum.

Each cycle of $-1$ consists of two elements whose sum is zero.
This gives the second term. Every remaining unit is of the form
$u=-v$, where $v\in H$ and $v\ne1$. If $v$ is of order $2^b$,
then so is $u$, since $-1\notin H$ and $b\geq1$.
Moreover, $v$ belongs to the kernel of reduction modulo
$2^{e-b}$ but not to that modulo $2^{e-b+1}$, the latter
having order $2^{b-1}$. Thus $\nu_2(u+1)=e-b$ for any
positive integer representative of $u$. Applying
Lemma~\ref{lem:geometric-sum-valuation} to $u^2$, we obtain
\[
\nu_2(1+u+\cdots+u^{2^b-1})
=\nu_2(1+u)+\nu_2\left(\sum_{i=0}^{2^{b-1}-1}u^{2i}\right)
=e-b+b-1=e-1.
\]
Hence the sum of the elements of each cycle is congruent to
$2^{e-1}$ modulo $2^e$. Consequently, a fixed multiset has
sum zero if and only if $r/2^b$ is an even integer.
For each $b$ satisfying this condition there are $\varphi(2^b)$
choices of $v$. Counting the possible multiplicities of the
$2^{e-b-1}$ cycles gives the last sum.\end{proof}

For $e=1$ the result is given by Corollary~\ref{thm:formulap=2}. Finally, we consider the case $r=3$.

\begin{corollary}\label{cor:uniform-triangles}
Let $p\geq5$ be a prime. Then
\[
N_{p^e}(3)=\frac{1}{6}
\begin{cases}
p^{e-1}(p-2)+7,&p\equiv1\pmod3,\\
p^{e-1}(p-2)+3,&p\equiv2\pmod3.
\end{cases}
\]
Moreover, $N_3(3)=1$, $N_{3^e}(3)=(3^{e-1}+3)/6$
for $e\geq2$, and $N_{2^e}(3)=0$ for $e\geq1$.
\end{corollary}

\begin{proof}
The assertion for $p=2$ follows from the parity of $r$.
Let $p$ be odd. Taking the orbits under $\mathbb Z_m^*$ first,
we obtain a unique representative of each orbit of the form
$(1,x,-1-x)$, where both $x$ and $1+x$ are units.
There are $p^{e-1}(p-2)$ choices of $x$.

Consider the induced action of $\symg{3}$ on these orbits.
The transposition interchanging the first two coordinates
maps $x$ to $x^{-1}$. Since $1+x$ is a unit, the equality
$(x-1)(x+1)=0$ in $\mathbb Z_m$ implies $x=1$.
Hence each transposition fixes precisely one orbit.
The cyclic permutation taking $(1,x,-1-x)$ to $(x,-1-x,1)$
maps $x$ to $-(1+x)/x$. Thus the fixed points of either
$3$-cycle are precisely the solutions of
\[
x^2+x+1\equiv0\pmod{p^e}.
\]
For $p\geq5$, each solution satisfies $x\not\equiv1\pmod p$.
Conversely, each unit of order three has non-trivial image
modulo $p$, since the kernel of reduction is a $p$-group.
Hence the solutions are precisely the units of order three.
By cyclicity, there are two such units if $p\equiv1\pmod3$
and none otherwise. For $p=3$ the unique solution modulo $3$
is $1$. It does not lift modulo $9$, since
$(1+3k)^2+(1+3k)+1\equiv3\pmod9$.
The assertion now follows from Burnside's lemma.
\end{proof}

For instance, we obtain
\[
\begin{array}{c|rrrrrrrr}
m&5&25&125&7&49&343&11&121\\ \hline
N_m(3)&1&3&13&2&7&42&2&17
\end{array}
\]

For a hyperbolic signature $\sigma=(0;m^r)$ admissible for
$\mathbb Z_m$, the number $N_m(r)$ counts the classes of
topologically equivalent actions of $\mathbb Z_m$ on a surface
of genus $g=1+(r(m-1)-2m)/2$.
By Theorem~\ref{thm:Harvey+NedelaGupta1}, the same number
is obtained for a hyperbolic signature $(\gamma;m^r)$
admissible for $\mathbb Z_n$, where $\gamma\geq1$.

\section{Concluding remarks}
\noindent{}Our approach to the enumeration problem is based on the
hyperbolic uniformization of compact Riemann surfaces and
is therefore restricted to surfaces of genus $g\geq 2$.
For completeness, we briefly discuss the remaining two cases.
By the uniformization theorem, surfaces of genus zero and one
admit spherical and Euclidean geometries, respectively.
Accordingly, the fundamental groups of the quotient orbifolds
are discrete groups of orientation-preserving isometries of
the sphere or the Euclidean plane rather than the hyperbolic
plane. Nevertheless, the correspondence between cyclic
actions and epimorphisms from orbifold fundamental groups
remains valid.

The admissible quotient signatures and the corresponding
numbers of order-preserving epimorphisms onto $\mathbb Z_n$
are given by Mednykh and Nedela~\cite[Corollaries~4.2
and~4.3]{mednykh2007enumeration}.
For the sphere, the only admissible quotient signature
for $n\geq2$ is $(0;n,n)$.
For the torus, the admissible quotient signatures are
\[
(0;2^4),\quad (0;3^3),\quad (0;2,4^2),\quad (0;2,3,6),
\]
corresponding to $n=2,3,4,6$, respectively, together
with the signature $(1;\emptyset)$, corresponding to
free cyclic actions of arbitrary order.
We show that each admissible signature determines
a unique topological equivalence class of cyclic
actions of a prescribed order.

In all the branched cases, the number of order-preserving
epimorphisms onto $\mathbb Z_n$ is equal to $\phi(n)$.
On the other hand, the group $\mathbb Z_n^*$ acts freely
on the set of these epimorphisms by postcomposition.
Indeed, if an epimorphism $\eta$ satisfies $u\eta=\eta$
for some $u\in\mathbb Z_n^*$, then the surjectivity of
$\eta$ implies that $u=1$.
Consequently, every orbit has length $\phi(n)$, and hence
there is precisely one orbit. Thus, even without considering
the action induced by orientation-preserving homeomorphisms
of the quotient orbifold, we obtain a unique topological
equivalence class.

It remains to consider free cyclic actions on the torus.
In this case, the fundamental group of the quotient surface
is isomorphic to $\mathbb Z^2$, and the epimorphisms onto
$\mathbb Z_n$ correspond to pairs
$(a,b)\in\mathbb Z_n^2$ satisfying $\gcd(a,b,n)=1$.
The number of such pairs is given by the Jordan totient
function $\phi_2(n)$.

The orientation-preserving homeomorphisms of the torus
induce the group $\mathrm{SL}(2,\mathbb Z)$ on its
fundamental group. By the surjectivity of the reduction
homomorphism
\[
\mathrm{SL}(2,\mathbb Z)
\longrightarrow \mathrm{SL}(2,\mathbb Z_n),
\]
it suffices to establish the transitivity of
$\mathrm{SL}(2,\mathbb Z_n)$ on the above pairs.
For any such pair $(a,b)$, there exist
$x,y\in\mathbb Z_n$ satisfying $ax+by=1$.
Consequently,
\[
\begin{pmatrix}
	a & b\\
	-y & x
\end{pmatrix}
\in\mathrm{SL}(2,\mathbb Z_n).
\]
Since $(a,b)$ is the image of $(1,0)$ under right
multiplication by this matrix, the required transitivity
follows. Alternatively, since $\mathrm{SL}(2,\mathbb Z_n)$
is generated by the matrices corresponding to the
automorphisms in~\eqref{aut:maltsev}, transitivity can
also be established by the same argument as in Claim~1
of the proof of Proposition~\ref{thm:harveyModification}.
Hence, for surfaces of genus zero and one, every prescribed
order of the cyclic group and every admissible quotient
signature determine exactly one topological equivalence
class of cyclic actions.

Turning to the arithmetic aspects of our enumeration
formula, we observe that the restriction to prime powers
in Subsection~\ref{subsec:uniform} is not essential.
Indeed, the approach developed there applies equally
well to uniform signatures of the form $\sigma=(0;m^r)$,
where $m\geq2$ is an arbitrary integer.
The enumeration of fixed multisets in this more general
setting requires a more detailed analysis of the structure
of the group of units $\mathbb{Z}_m^*$ and its action
on itself by multiplication.
Although the resulting formulas are arithmetically more
involved, their derivation requires essentially the same
mathematical tools as in the prime power case.

Finally, as accompanying material to this paper, we provide
an online catalogue of cyclic group actions on closed
orientable surfaces~\cite{GKN26-cyclic}, available at
\begin{center}
	\url{https://www.savbb.sk/~karabas/science/cyclicactions.html}.
\end{center}
The current version covers surfaces of genera $2$ to $49$.
For each admissible combination of the surface genus,
the group order and the quotient signature, the catalogue
provides the number of order-preserving epimorphisms,
the number of their equivalence classes under automorphisms
of the cyclic group, and the number of topological
equivalence classes of cyclic actions.
The data are available in JSON format, together with
a software tool for their extraction and further processing.

\section*{Acknowledgements}
\noindent{}The authors of this article were partially supported by the grant VEGA~2/0056/25 of the Slovak Ministry
of Education. 
The second and the third author 
were partially supported by the grant No.~APVV-23-0076 of the Slovak Research and
Development Agency. 
The first author was partially supported by the Seal of Excellence SoE/2026/07 TOPRIPS grant. 
The third author was supported by the grant of the Natural Science Foundation of Hebei Province (Project No. A2023205045) 
and by the 111 Center (Grant No. D26018).

\section*{Tool use}
\noindent{}The authors used large language models (Google Gemini and
OpenAI ChatGPT) to improve the grammar, style and clarity
of the manuscript and to check the consistency of mathematical
notation and indexing. In addition, the use of generating
functions in Subsection~\ref{subsec:uniform} was suggested by ChatGPT.
The authors independently verified the mathematical arguments
and take full responsibility for the content of the paper.

\bibliographystyle{plain}
\bibliography{equiactions}

\end{document}